\documentclass[11pt]{amsart}
\usepackage{amssymb}
\usepackage[mathscr]{eucal}
\usepackage{hyperref}
\usepackage{url}
\usepackage[all]{xy}
\usepackage{array}
\usepackage{comment}
\usepackage{tikz-cd}
\usepackage[OT2,T1]{fontenc}
\usepackage[margin=1.15in]{geometry}
\DeclareSymbolFont{cyrletters}{OT2}{wncyr}{m}{n}
\DeclareMathSymbol{\Sha}{\mathalpha}{cyrletters}{"58}
\makeatletter
\let\@wraptoccontribs\wraptoccontribs
\makeatother

\newtheorem{thma}{Theorem}
\newtheorem{cora}[thma]{Corollary}
\newtheorem{rema}[thma]{Remark}

\newtheorem{thm}{Theorem}[section]
\newtheorem{lem}[thm]{Lemma}
\newtheorem*{conjecture*}{Conjecture}

\newtheorem{cor}[thm]{Corollary}
\newtheorem{prop}[thm]{Proposition}

\theoremstyle{definition}
\newtheorem{rem}[thm]{Remark}
\newtheorem{defn}[thm]{Definition}
\newtheorem{example}[thm]{Example}

\newcommand{\rank}{\mathrm{rank}}
\numberwithin{equation}{section}

\def\Z{\mathbb{Z}}
\def\Q{\mathbb{Q}}
\def\F{\mathbb{F}}

\def\O{\mathcal{O}}

\def\cR{\mathcal{R}}

\def\r{\mathfrak{r}}

\def\p{\mathfrak{p}}

\def\q{\mathfrak{q}}

\def\P{\mathfrak{P}}
\def\Hom{\mathrm{Hom}}
\def\Gal{\mathrm{Gal}}

\def\ord{\mathrm{ord}}

\def\inv{\mathrm{inv}}

\def\Frob{\mathrm{Fr}}
\def\image{\mathrm{image}}
\def\Im{\mathrm{Im}}
\def\Sel{\mathrm{Sel}}

\def\loc{\mathrm{loc}}

\def\ur{\mathrm{ur}}

\def\Br{\mathrm{Br}}

\def\res{\mathrm{res}}

\def\too{\longrightarrow}

\def\weil{\mathrm{Weil}}
\def\dirsum#1{\underset{#1}{\textstyle\bigoplus}}

\def\Hu{H^1_\ur}

\author{Minseok Kim}
\address{Research Institute of Basic Sciences, Seoul National University, Seoul 08826, Republic of Korea}
\email{\href{mailto:minseokkim.math@gmail.com}{minseokkim.math@gmail.com}}
\author{Myungjun Yu}
\address{Department of Mathematics, Yonsei University, Seoul 03722, Republic of Korea}
\email{\href{mailto:mjyu@yonsei.ac.kr}{mjyu@yonsei.ac.kr}}
\title{Growth of Tate--Shafarevich groups under quadratic twistS}

\begin{document}
\begin{abstract}
Let $K$ be a number field. We prove that for every elliptic curve
$E/K$ and every positive integer $n$, there are infinitely many
quadratic twists $E'$ of $E$ such that the Tate--Shafarevich
group of $E'$ contains a direct summand isomorphic to
$(\Z/2\Z)^{2n}$, while the Mordell--Weil ranks of these twists
remain bounded independently of $n$.
We establish the same result for principally polarized abelian
varieties $A/K$ with a nontrivial rational $2$-torsion point
under an additional hypothesis on the Galois action on $A[2]$.
Our method simultaneously controls the dimension
of the $2$-Selmer group and the rank of the induced
Cassels--Tate pairing under quadratic twisting.

For an arbitrary abelian variety, we obtain a lower bound for
the increase in the rank of the induced Cassels--Tate pairing
in terms of the Weil pairing on the rational $2$-torsion of
the variety and its dual.
When all $2$-torsion points are rational, we determine the
exact increases in both the $2$-Selmer dimension and the
pairing rank.
\end{abstract}
\maketitle

\section{Introduction}

We study the $2$-torsion in the Tate--Shafarevich groups of quadratic
twists of a fixed abelian variety over a number field. We show that
these groups can be arbitrarily large for every elliptic curve, for principally polarized abelian varieties satisfying the hypotheses of
Theorem~\ref{thm:ppav}, and for abelian varieties whose rational
$2$-torsion pairs nontrivially with that of the dual via the Weil pairing.
More precisely, we construct quadratic twists
for which the rank of the Cassels--Tate pairing on the $2$-Selmer groups
grows, and in the first two cases the Mordell--Weil ranks remain bounded.

We first recall the relation between the Selmer group and the
Tate--Shafarevich group. For an abelian variety $A$ over a number
field $K$, the Kummer exact sequence gives rise to the exact sequence
$$
0\longrightarrow A(K)/2A(K)
\longrightarrow \Sel_2(A/K)
\longrightarrow \Sha(A/K)[2]
\longrightarrow 0.
$$
Consequently,
\begin{equation}\label{eqrank}
\dim_{\F_2}\Sel_2(A/K)
=\rank \,A(K)+\dim_{\F_2}A(K)[2]
+\dim_{\F_2}\Sha(A/K)[2].
\end{equation}
The group $\Sha(A/K)$ is conjectured to be finite. One can ask how
large its $p$-torsion can be as the variety or the ground field varies,
or within a twist family of a fixed variety.

For elliptic curves $E/K$, several unboundedness results are known.
Cassels~\cite{cassels6} proved that $\Sha(E/\mathbb Q)[3]$ can be
arbitrarily large as $E/\mathbb Q$ varies.
Kloosterman~\cite{KloostermanLargeSha} proved a corresponding result for
every prime $p$, allowing both $E$ and $K$ to vary with $[K:\mathbb Q]$
bounded in terms of $p$. Matsuno~\cite{MatsunoLargeSha} proved that, for
a fixed cyclic extension $K/\mathbb Q$ of degree $p$, the $p$-rank of
$\Sha(E/K)$ is unbounded as $E$ ranges over elliptic curves defined over
$\mathbb Q$.

One can also fix the abelian variety and vary the extension. For an
elliptic curve $E/K$ with full $K$-rational $p$-torsion,
Clark~\cite{Clark2005} proved that $\Sha(E/L)[p]$ is unbounded as $L$
ranges over degree-$p$ extensions of $K$. Clark and
Sharif~\cite{ClarkSharif2010} subsequently removed the rational
$p$-torsion hypothesis. For any abelian variety $A/K$ and any integer $n\geq2$, Ouyang and Xie~\cite[Theorem~4.11]{OX22} proved that the
$n$-rank of $\Sha(A/L)$ is unbounded as $L$ ranges over
cyclic extensions of $K$ of degree $n$. See also~\cite{OYunboundedness}.

In this paper, we fix the ground field and vary the quadratic twist. 
Mazur and Rubin~\cite{H10} and Yu~\cite{2sel} proved that the $2$-Selmer ranks of quadratic twists of a fixed elliptic curve can be arbitrarily large.
However, it is unclear from these results alone whether this growth
comes from the Mordell--Weil rank, the $2$-torsion in the
Tate--Shafarevich group, or both (see \eqref{eqrank}).
Atake~\cite{AtakeLargeSha} proved that $\Sha[2]$ is unbounded among the
quadratic twists of certain elliptic curves over $\Q$ with a rational
point of order $2$. Under suitable hypotheses, Yu~\cite{YuLargeSha}
proved unboundedness of $\Sha[2]$ for quadratic twists of a fixed elliptic curve
over $\Q$ after base change to a fixed quadratic field. In higher
dimension, Flynn~\cite[Theorem~1]{FlynnLargeTwo} proved that for each
$g\geq1$ there exists an absolutely simple Jacobian of dimension $g$
over $\Q$ with unbounded $\Sha[2]$ among its quadratic twists. Here
we work over an arbitrary number field and give conditions on a given
abelian variety under which one can realize this growth with uniformly
bounded Mordell--Weil rank. For further results on quadratic twist
families, see \cite{BKLOS}.

To distinguish growth in $\Sha[2]$ from growth in the Mordell--Weil
rank, we use the Cassels--Tate pairing on the $2$-Selmer groups. Let
$A/K$ be an abelian variety and let $B=A^\vee$ be its dual. Put
$$
C_A:=\frac{\Sha(A/K)[2]}{2\Sha(A/K)[4]},
\qquad
C_B:=\frac{\Sha(B/K)[2]}{2\Sha(B/K)[4]}.
$$
The Cassels--Tate pairing
$$
\Sha(A/K)\times\Sha(B/K)\longrightarrow\mathbb Q/\Z
$$
has the maximal divisible subgroups as its left and right kernels. Its
restriction to the $2$-torsion subgroups induces a nondegenerate pairing
$$
C_A\times C_B\longrightarrow\mathbb Q/\Z.
$$
In particular, $\dim_{\F_2}C_A=\dim_{\F_2}C_B$.

Pulling back the Cassels--Tate pairing along the natural maps from the
$2$-Selmer groups to $\Sha[2]$ gives a pairing
$$
\langle\ ,\ \rangle_A\colon
\Sel_2(A/K)\times\Sel_2(B/K)\longrightarrow\tfrac12\Z/\Z.
$$
Its left and right kernels are the images of the corresponding
$4$-Selmer groups. Thus it induces a nondegenerate pairing
$$
\frac{\Sel_2(A/K)}{[2]\Sel_4(A/K)}
\times
\frac{\Sel_2(B/K)}{[2]\Sel_4(B/K)}
\longrightarrow\tfrac12\Z/\Z,
$$
where $[2]\Sel_4(A/K)$ denotes the image of
$$
\Sel_4(A/K)\longrightarrow\Sel_2(A/K)
$$
under the map induced by $[2]:A[4]\to A[2]$, and similarly for $B$.
Since $A(K)/4A(K)\to A(K)/2A(K)$ is surjective, the snake lemma applied
to the Kummer exact sequences for multiplication by $4$ and $2$ gives
$$
C_A\simeq\frac{\Sel_2(A/K)}{[2]\Sel_4(A/K)}.
$$
We write
$$
r_2(A):=\dim_{\F_2}\Sel_2(A/K),
\qquad
c_2(A):=\dim_{\F_2}C_A,
\qquad
m(A):=\dim_{\F_2}A(K)[2].
$$
Thus $c_2(A)$ is the rank of the induced Cassels--Tate pairing
$\langle\, ,\,\rangle_A$ on the $2$-Selmer groups, and
$c_2(A)=c_2(B)$. We use the same notation for quadratic twists
and for the dual variety. Note also that
$$
c_2(A) \leq \dim_{\F_2}\Sha(A/K)[2].
$$
Hence any lower bound for $c_2(A^\chi)$ gives a lower bound for
$\dim_{\F_2}\Sha(A^\chi/K)[2]$.

For a field $F$, we write $G_F$ for its absolute Galois group.
\subsection*{Main results}
Our first main result concerns principally polarized abelian
varieties with a nontrivial rational $2$-torsion point.

\begin{thma}\label{thm:ppav}
Let $A$ be a principally polarized abelian variety over a number field
$K$, and put $L=K(A[2])$. Suppose that $A(K)[2]\neq0$ and that there
is an element $\bar\omega\in\Gal(L/K)$ of odd order such that
$$
\dim_{\F_2}A[2]^{\bar\omega}=2.
$$
Then, for every integer $n\geq1$, there are infinitely many quadratic
characters $\chi\in\Hom(G_K,\mu_2)$ such that
$$
r_2(A^\chi)=r_2(A)+2n+2,
\qquad
c_2(A)+2n\leq c_2(A^\chi)\leq c_2(A)+2n+2.
$$
If $m(A)=2$, then these characters satisfy $c_2(A^\chi)=c_2(A)+2n$.
\end{thma}

We refer to the condition on $\Gal(L/K)$ in Theorem~\ref{thm:ppav} as
condition~$(\mathrm{U})$. Since $A(K)[2]\subseteq A[2]^{\bar\omega}$,
it implies $m(A)\leq2$. Every elliptic curve satisfies
condition~$(\mathrm{U})$, with $\bar\omega=1$. For Jacobians of odd
degree hyperelliptic curves, condition~$(\mathrm{U})$ can be read off
from the Galois action on the roots; see
Proposition~\ref{hyperelliptic}. For example, let $g\geq2$, let
$h\in K[x]$ be a polynomial of degree $2g$ with $h(0)\neq0$ whose
Galois group contains the alternating group $A_{2g}$, for instance
$\Gal(h)\simeq S_{2g}$, and let $J$ be the Jacobian of
$y^2=x\,h(x)$.
Then $J(K)[2]\simeq\Z/2\Z$, and $J$ satisfies the hypotheses
of Theorem~\ref{thm:ppav}. Consequently, for every integer
$n\geq1$, there are infinitely many quadratic twists satisfying
$$
\dim_{\F_2}\Sha(J^\chi/K)[2]\geq c_2(J)+2n,
\qquad
\rank \, J^\chi(K)\leq r_2(J)-c_2(J)+1.
$$

Our main result for elliptic curves applies to every elliptic curve
over an arbitrary number field.

\begin{thma}\label{thm:main-elliptic}
Let $E$ be an elliptic curve over a number field $K$. For every integer
$n\geq1$, there are infinitely many quadratic characters
$\chi\in\Hom(G_K,\mu_2)$ such that
$$
r_2(E^\chi)=r_2(E)+2n+2,
\qquad
c_2(E^\chi)\geq c_2(E)+2n.
$$
If $E(K)[2]\ne0$, these characters may be chosen so that
$$
c_2(E)+2n
\leq c_2(E^\chi)
\leq c_2(E)+2n+2.
$$
\end{thma}

For an arbitrary abelian variety, we bound the increase in $c_2$ from
below using the Weil pairing on the rational $2$-torsion points. Let $\rho(A)$ denote the
rank of the pairing
$$
A(K)[2]\times B(K)[2]\longrightarrow\mu_2
$$
induced by the Weil pairing.

\begin{thma}\label{thm:general}
Let $A$ be an abelian variety of dimension $g$ over a number field $K$,
and let $B=A^\vee$. For every integer $n\geq1$, there are infinitely
many quadratic characters $\chi\in\Hom(G_K,\mu_2)$ such that
\begin{align*}
r_2(A)+(n+1)\,m(A)&\leq r_2(A^\chi)\leq r_2(A)+2g(n+1),\\
r_2(B)+(n+1)\,m(B)&\leq r_2(B^\chi)\leq r_2(B)+2g(n+1),\\
c_2(A^\chi)&\geq c_2(A)+\rho(A)\,n.
\end{align*}
If $A(K)[2]=A[2]$, then $\rho(A)=2g$, and these characters satisfy
\begin{align*}
r_2(A^\chi)&=r_2(A)+2g(n+1),\qquad r_2(B^\chi)=r_2(B)+2g(n+1),\\
c_2(A^\chi)&=c_2(A)+2gn.
\end{align*}
\end{thma}
For the Jacobian $J$ of $y^2=xh(x)$ considered above, we have
$\rho(J)=0$, since the Weil pairing vanishes on
$J(K)[2]\times J(K)[2]$. In this case,
Theorem~\ref{thm:ppav} strengthens the lower bound
$c_2(J^\chi)\geq c_2(J)$ in Theorem~\ref{thm:general} to
$c_2(J^\chi)\geq c_2(J)+2n$.

For an example with $\rho(J)>0$, let $J$ be the Jacobian of
$y^2=(x-\alpha_1)(x-\alpha_2)h(x)$, where $g\geq2$,
$\alpha_1\neq\alpha_2$ lie in $K$, and $h$ is irreducible of
degree $2g-1$. Then $m(J)=\rho(J)=2$ (Example~\ref{exhyp2}),
so Theorem~\ref{thm:general} gives
$c_2(J^\chi)\geq c_2(J)+2n$.
If, moreover, $\Gal(h)$ contains a $(2g-1)$-cycle, then $J$
satisfies condition~$(\mathrm{U})$,
so Theorem~\ref{thm:ppav} gives the exact increases
$2n+2$ in $r_2$ and $2n$ in $c_2$.

The preceding theorems give the following consequence concerning
the structure of the Tate--Shafarevich groups of quadratic twists.

\begin{cora}\label{cor:sha}
Let $A$ be an abelian variety over a number field $K$.
For every integer $n\geq1$, there are infinitely many quadratic
twists $A'$ of $A$ such that $\Sha(A'/K)$ contains a direct
summand isomorphic to
$$
(\Z/2\Z)^{c_2(A)+n\rho(A)}.
$$
If $A$ satisfies the hypotheses of Theorem~\ref{thm:ppav}
or is an elliptic curve, $\rho(A)$ may be replaced by $2$.
\end{cora}

\begin{proof}
Put $G=\Sha(A/K)$ and choose an $\F_2$-linear complement $U$
to $2G[4]$ in $G[2]$. Since
$$
G[2]\cap 2G=2G[4],
$$
the natural map $U\to G/2G$ is injective. Hence it admits
an $\F_2$-linear left inverse $G/2G\to U$. Composing this
left inverse with the quotient map $G\to G/2G$ gives a map
$r: G\to U$ such that $r|_U = \mathrm{id}_U$. Thus $U$ is a direct summand of $G$, and
$$
U\simeq G[2]/2G[4]\simeq(\Z/2\Z)^{c_2(A)}.
$$
Applying this observation to the quadratic twists in
Theorems~\ref{thm:ppav}, \ref{thm:main-elliptic}
and~\ref{thm:general} proves the assertion.
\end{proof}

Note that no finiteness assumption on the Tate--Shafarevich
groups is required.

\begin{rema}\label{rem:mwrank}
Since $A^\chi(K)[2]=A(K)[2]$ and
$\dim_{\F_2}\Sha(A^\chi/K)[2]\geq c_2(A^\chi)$, the Kummer exact sequence
gives
$$
\rank \, A^\chi(K)\leq r_2(A^\chi)-c_2(A^\chi)-m(A).
$$
Hence the twists in Theorems~\ref{thm:ppav} and~\ref{thm:main-elliptic}
satisfy
$$
\rank \, A^\chi(K)\leq r_2(A)-c_2(A)-m(A)+2,
$$
and, when $A(K)[2]=A[2]$, the twists in Theorem~\ref{thm:general}
satisfy $\rank \, A^\chi(K)\leq r_2(A)-c_2(A)$. In these cases, the
Mordell--Weil ranks remain bounded independently of $n$, while the
dimensions of $\Sha[2]$ grow. For general $A$, the bound obtained from
Theorem~\ref{thm:general} grows with $n$ unless $\rho(A)=2g$.
\end{rema}
For some elliptic curves, we obtain a more precise result. If
$E(K)[2]=E[2]$ and $[K(E[4]):K]>4$, then, for every $n\geq1$,
there are infinitely many quadratic characters $\chi$ such that
$$
r_2(E^\chi)=r_2(E)+2n,
\qquad
c_2(E^\chi)=c_2(E)+2n.
$$
We prove this in Proposition~\ref{ellipticcase}. Under the additional
assumptions that $\rank \, E(K)=0$ and
$\Sha(E/K)[2^\infty]\simeq(\Z/2\Z)^{2k}$,
Corollary~\ref{rank0twist} shows that these twists satisfy
$$
\rank \, E^\chi(K)=0,
\qquad
\Sha(E^\chi/K)[2^\infty]\simeq(\Z/2\Z)^{2k+2n}.
$$

\subsection*{Relation to distribution results}
Smith~\cite{smith1,smith2} determines the distributions of
$\ell^\infty$-Selmer groups in certain twist families.
In particular, his results determine the distribution of the
$\ell$-primary parts of the Tate--Shafarevich groups modulo
their maximal divisible subgroups.
For quadratic twists, his hypotheses hold, for example, for
elliptic curves with $\Gal(K(E[2])/K)\simeq S_3$ and for
Jacobians of curves $y^2=f(x)$ with $\deg f=2g+1$ and
$\Gal(f)=S_{2g+1}$ when $g>1$
\cite[Section~3]{smith2}.

Our approach is constructive and applies to arbitrary abelian
varieties over number fields, without imposing any restrictions
on the Galois action on their $2$-torsion.
In Theorem~\ref{thm:general}, we obtain bounds on the changes
in the $2$-Selmer dimension and the rank of the induced
Cassels--Tate pairing. For elliptic curves, we obtain stronger
results without any additional hypotheses.
Moreover, our construction allows us to specify twisting primes
by suitable Chebotarev conditions. For instance, in
Corollary~\ref{rank0twist}, the quadratic characters can be
chosen to be ramified at exactly $n$ finite primes.

\subsection*{Outline of the method}
Following Smith~\cite{governing}, we compare the Cassels--Tate
pairings of an abelian variety and its quadratic twist on their common
Selmer classes. Morgan and Smith~\cite[Section~8.2]{MorganSmithField}
give a general description of their sum. Under different hypotheses,
Morgan~\cite[Theorem~5.8]{MorganKummer} realizes prescribed admissible
pairings while keeping the $2$-Selmer group fixed. In
Section~\ref{sec3}, we give the cochain calculation allowing a
nontrivial Galois action on $A[2]$. We combine it with the method of
Mazur and Rubin~\cite{H10} for changing the local Selmer condition at
a prime of good reduction. This allows us to enlarge the Selmer groups
and compute the new pairing on the old classes at each step.

The key step is Proposition~\ref{twist}. Let $L=K(A[2])$. Given
$\tau\in G_L$ and an auxiliary element $\omega$ of odd order commuting
with $\tau^2$ in a suitable finite quotient of $G_K$, we choose a prime
$\q$ whose Frobenius element is $\tau^2\omega$ and a quadratic
character $\chi$ ramified at $\q$. Then $\Sel_2(A^\chi/K)$ lies between
$\Sel_2(A/K)$ and the relaxed Selmer group at $\q$, the new Selmer
classes are detected by evaluation at an inertia element at $\q$, and
$$
\langle a,b\rangle_\chi-\langle a,b\rangle_A
=\langle a(\tau),b(\tau)\rangle_{\weil}
\qquad(a\in\Sel_2(A/K),\ b\in\Sel_2(B/K)).
$$
Here and throughout the paper, $\langle\, ,\,\rangle_{\weil}$
denotes the Weil pairing $A[2] \times B[2] \to \mu_2$, where we
identify $\mu_2$ with $\frac12\Z/\Z$.
As we show in Section~\ref{sec3}, the correction term
$\langle a(\tau),b(\tau)\rangle_{\weil}$ depends only on
$\tau^2$, while $\omega$ determines the local fixed space
$A(K_\q)[2]=A[2]^\omega$.
Evaluation at an inertia element $\eta$ at $\q$ with
$\chi(\eta)=-1$ embeds the quotient of the new Selmer group
by the old one into this space.

We then iterate. At each step, $\tau$ is an inertia element at the
previous twisting prime. The correction term then vanishes on the older
Selmer classes and is given by the Weil pairing on the classes added in
the previous step. The Kummer images of the rational $2$-torsion points
lie in the kernels of the pairing before the next twist, and this gives
Theorem~\ref{thm:general}. Under condition~$(\mathrm{U})$, we choose
$\omega$ with $\dim_{\F_2}A[2]^\omega=2$. The parity theorem of
Morgan~\cite{morgan}, which extends Kramer's theorem~\cite{kramer81} on elliptic curves to
principally polarized abelian varieties, then shows that each twist adds
exactly two Selmer classes, one of which is the Kummer image of a
rational $2$-torsion point. This allows us to make the pairing
nondegenerate on each new pair of classes while keeping control of the
kernel, which gives Theorem~\ref{thm:ppav}. For elliptic curves without
rational $2$-torsion, we instead prescribe the local character at the
twisting prime, and we realize it globally using an auxiliary prime
whose Frobenius element has odd order.

Section~\ref{sec2} recalls local conditions, duality and parity for
$2$-Selmer groups. Section~\ref{sec3} compares Cassels--Tate pairings
under quadratic twisting and proves Proposition~\ref{twist}.
Section~\ref{sec4} proves Theorem~\ref{thm:general}. Section~\ref{sec5}
proves Theorem~\ref{thm:ppav} and discusses hyperelliptic Jacobians.
Section~\ref{sec6} treats elliptic curves. It proves
Theorem~\ref{thm:main-elliptic} and the refinements for elliptic curves
with full rational $2$-torsion.

\subsection*{Methodology}
The authors used OpenAI's ChatGPT (GPT-6) for proofreading,
language editing, and literature searches, as well as for
assistance in simplifying the proofs of
Theorem~\ref{thm:main-elliptic} and Proposition~\ref{hyperelliptic}.
The author takes full responsibility for all mathematical
content of the manuscript.

\section{Selmer groups}\label{sec2}
In this section, we collect the results on $2$-Selmer groups we
use. Most of them are well known. We include proofs of the statements
for which we could not find a convenient reference.

Let $K$ be a number field, and let $v$ be a place of $K$. We denote the
completion of $K$ at $v$ by $K_v$. Let $A$ be an abelian variety of
dimension $g$ defined over $K$, and let $B$ be its dual. Put
$$
L:=K(A[2]).
$$
The Weil pairing identifies $B[2]$ with $\Hom(A[2],\mu_2)$ as a
$G_K$-module, so $L=K(B[2])=K(A[2],B[2])$. For
$\chi\in\Hom(G_K,\mu_2)$, let $A^\chi$ be the quadratic twist of $A$ by $\chi$.
There is a canonical $G_K$-isomorphism $A[2]\cong A^\chi[2]$. In
particular, $A^\chi(K)[2]=A(K)[2]$ and $K(A^\chi[2])=L$. We identify
$B^\chi$ with $(A^\chi)^\vee$. Write
$$\delta_2^\chi:A^\chi(K)/2A^\chi(K)\to H^1(K,A^\chi[2]) = H^1(K, A[2])$$ for the global Kummer
map. For the trivial character, write $\delta_2$. For $d\in K^\times$,
let $\chi_d:G_K\to\mu_2$ be given by
$\chi_d(\sigma)=\sigma(\sqrt d)/\sqrt d$. We write $A^d$ and
$\delta_2^d$ for $A^{\chi_d}$ and $\delta_2^{\chi_d}$, respectively.

\begin{defn}
For a place $v$ of $K$, let
$$
\loc_v : H^1(K,A[2]) \to H^1(K_v,A[2])
$$
denote the restriction map. For $c\in H^1(K,A[2])$, write
$c_v:=\loc_v(c)$.

For a place $v$ of $K$ and $\chi\in\Hom(G_{K_v},\mu_2)$, define
$$
\gamma_v(\chi):=\image\bigl(A^\chi(K_v)/2A^\chi(K_v)\rightarrow
H^1(K_v,A^\chi[2])\cong H^1(K_v,A[2])\bigr).
$$
For the trivial character $1_v$, this is the usual local Kummer image
$$
\gamma_v(1_v)=\image\bigl(A(K_v)/2A(K_v)\to H^1(K_v,A[2])\bigr).
$$
For a local character $\chi_v$, let $F_v$ be the fixed field of
$\ker(\chi_v)$. As in the proof of \cite[Proposition~5.2]{alc}, the
local Kummer map induces an isomorphism
\begin{equation}\label{eq:intersection}
  N_{F_v/K_v}A(F_v)/2A(K_v)
  \xrightarrow{\ \sim\ } \gamma_v(1_v)\cap\gamma_v(\chi_v).
\end{equation}
In particular, as in \cite[Lemma~10.8]{morgan}, the local norm index is
\begin{equation}\label{defh}
  h_v(\chi_v):=\dim_{\F_2}
  \frac{\gamma_v(1_v)}{\gamma_v(1_v)\cap\gamma_v(\chi_v)}
  =\dim_{\F_2}\frac{A(K_v)}{N_{F_v/K_v}A(F_v)}.
\end{equation}
For $\chi_v=1_v$, the norm is the identity and $h_v(1_v)=0$.

For a non-archimedean place $v$ with residue characteristic different
from $2$, if $A$ has good reduction at $v$, define
$$
\Hu(K_v,A[2]) := H^1(K_v^{\mathrm{ur}}/K_v,A[2]),
$$
where $K_v^{\ur}$ denotes the maximal unramified extension of $K_v$.

For $\chi \in \Hom(G_K,\mu_2)$, define
$$
\Sel_2(A^\chi/K):=\{c \in H^1(K,A[2]) : c_v \in \gamma_v(\chi_v)
\text{ for all places $v$} \},
$$
where $\chi_v=\chi|_{G_{K_v}}$. For a prime $\q$ and
$\psi\in\Hom(G_{K_\q},\mu_2)$, put
$$
\Sel_2(A/K,\psi):=\{ c\in H^1(K,A[2]) : c_v\in \gamma_v(1_v)
\ \text{for all} \ v\neq \q,\ c_\q\in\gamma_\q(\psi)\}.
$$
If $\chi$ is trivial, $\Sel_2(A^\chi/K)$ is the usual $2$-Selmer group
$\Sel_2(A/K)$. We put
$$
r_2(A):=\dim_{\F_2}\Sel_2(A/K)
\quad \text{and} \quad
r_2(A^\chi):=\dim_{\F_2}\Sel_2(A^\chi/K).
$$
\end{defn}

\begin{prop} \label{localcond}
Assume that $v\nmid 2\infty$, that $A$ has good reduction at $v$, and
that $\chi_v$ is unramified. Then
$\gamma_v(\chi_v)=\gamma_v(1_v)=\Hu(K_v,A[2]).$
\end{prop}
\begin{proof}
The second equality is the usual description of the Kummer image at a
prime of good reduction away from $2$. The first one follows from \eqref{eq:intersection} and \cite[Corollary 4.4]{mazurtower}.    
\end{proof}

\begin{prop} \label{ramunr}
Assume that $v\nmid 2\infty$, that $A$ has good reduction at $v$, and
that $\chi_v$ is ramified. Then
$\gamma_v(\chi_v) \cap \Hu(K_v,A[2])=0$.
\end{prop}
\begin{proof}
For elliptic curves, this is \cite[Lemma 2.11]{H10} or \cite[Lemma 5.5]{alc}. The same proofs apply to abelian varieties.
\end{proof}

\begin{defn}
Let $\q$ be a place of $K$. The relaxed $2$-Selmer group
$\Sel_2(A/K)^\q$ at $\q$ and the strict $2$-Selmer group
$\Sel_2(A/K)_\q$ at $\q$ are defined by the exact sequences
\begin{equation*}
\raisebox{19pt}{
\xymatrix@C=12pt@R=7pt{
0 \ar[r] & \Sel_2(A/K)^\q \ar[r] & H^1(K,A[2])
   \ar^-{\dirsum{v\ne\q}\loc_v}[rr]
   && \dirsum{v\ne\q}\displaystyle\frac{H^1(K_v,A[2])}{\gamma_v(1_v)} \\
0 \ar[r] & \Sel_2(A/K)_{\q} \ar[r] & \Sel_2(A/K) \ar^-{\loc_\q}[rr]
   && \gamma_\q(1_\q).
}}
\end{equation*}
\end{defn}

\begin{thm}\label{dual}
Let $\q$ be a finite place of $K$. Write $\gamma_\q^A(1_\q)$ and
$\gamma_\q^B(1_\q)$ for the local Kummer images of $A$ and $B$,
respectively. The images of
$$
\Sel_2(A/K)^\q
 \xrightarrow{\ \loc_\q\ }
 \frac{H^1(K_\q,A[2])}{\gamma_\q^A(1_\q)}
\quad\text{and}\quad
\Sel_2(B/K)
 \xrightarrow{\ \loc_\q\ }
 \gamma_\q^B(1_\q)
$$
are orthogonal complements under the pairing induced by the local Tate
pairing. Hence,
$$
\begin{aligned}
\dim_{\F_2}\Sel_2(A/K)^\q
-\dim_{\F_2}&\Sel_2(A/K)_\q
=\dim_{\F_2}\gamma_\q^B(1_\q)\\
+\dim_{\F_2}&\loc_\q\bigl(\Sel_2(A/K)\bigr)
-\dim_{\F_2}\loc_\q\bigl(\Sel_2(B/K)\bigr).
\end{aligned}
$$
In particular, if $\loc_\q(\Sel_2(A/K))=\loc_\q(\Sel_2(B/K))=0$, then
$$
\dim_{\F_2}\Sel_2(A/K)^\q
-\dim_{\F_2}\Sel_2(A/K)_\q
=\dim_{\F_2}\gamma_\q^B(1_\q).
$$
\end{thm}
\begin{proof}
The orthogonality assertion follows from Poitou--Tate duality
\cite[Theorem~2.3.4]{kolysys}. The local Kummer images
$\gamma_\q^A(1_\q)$ and $\gamma_\q^B(1_\q)$ are orthogonal complements
under local Tate duality. In particular,
$\gamma_\q^A(1_\q)$ is the kernel of the map from $H^1(K_\q,A[2])$
to the dual of $\gamma_\q^B(1_\q)$. This map is surjective since any
linear functional on $\gamma_\q^B(1_\q)$ extends to $H^1(K_\q,B[2])$.
Thus the induced pairing between
$$
H^1(K_\q,A[2])/\gamma_\q^A(1_\q)
\quad\text{and}\quad
\gamma_\q^B(1_\q)
$$
is perfect. By the orthogonality assertion,
$$
\dim_{\F_2}\Sel_2(A/K)^\q-r_2(A)
=
\dim_{\F_2}\gamma_\q^B(1_\q)
-\dim_{\F_2}\loc_\q\bigl(\Sel_2(B/K)\bigr).
$$
Also,
$$
r_2(A)-\dim_{\F_2}\Sel_2(A/K)_\q
=
\dim_{\F_2}\loc_\q\bigl(\Sel_2(A/K)\bigr).
$$
The remaining assertions follow by adding these two equalities.
\end{proof}

\begin{lem}\label{4torsion}
Let $\q$ be a prime of $K$ with $\q\nmid 2$. If
$A(K_\q)[4]=A(K_\q)[2]$, then the natural map
$A(K_\q)[2] \to A(K_\q)/2A(K_\q)$ is an isomorphism.
\end{lem}
\begin{proof}
See the proof of \cite[Lemma~3.1]{2sel}.
\end{proof}

The following lemma describes the local behavior at a twisting prime.

\begin{lem}\label{local}
Let $\q\nmid2$ be a prime of $K$ at which $A$ has good reduction, let
$\chi\in\Hom(G_{K_\q},\mu_2)$ be ramified, and put
$X_\q:=A(K_\q)[2]$. Write $\delta_\q^\chi$ for the local Kummer map of
$A^\chi$ over $K_\q$.
\begin{enumerate}
\item We have $A^\chi(K_\q)[4]=A^\chi(K_\q)[2]=X_\q$, and
$\delta_\q^\chi$ induces an isomorphism $X_\q\to\gamma_\q(\chi)$.
\item Let $\eta\in I_\q$ satisfy $\chi(\eta)=-1$, and let $c$ be a
cocycle representing a class in $H^1(K_\q,A[2])$. If this class lies in
$\gamma_\q(\chi)$, then $c(\eta)\in X_\q$ and the class of $c$ is
$\delta_\q^\chi(c(\eta))$. If this class lies in $\Hu(K_\q,A[2])$, then
$c(\eta)=0$.
\item We have
$\dim_{\F_2}\Hu(K_\q,A[2])=\dim_{\F_2}\Hu(K_\q,B[2])
=\dim_{\F_2}B(K_\q)[2]=\dim_{\F_2}X_\q$.
\item Let $F_w/K_\q$ be the ramified quadratic extension corresponding
to $\chi$. Then
$$
\dim_{\F_2}A(K_\q)/N_{F_w/K_\q}A(F_w)=\dim_{\F_2}X_\q.
$$
\end{enumerate}
\end{lem}

\begin{proof}
Since $\q\nmid2$ and $A$ has good reduction at $\q$, the inertia group
$I_\q$ acts trivially on $A[4]$. We identify $A^\chi[4]$ with $A[4]$, on
which $s\in G_{K_\q}$ acts by $R\mapsto\chi(s)s(R)$.

Let $R\in A^\chi(K_\q)[4]$, and let $\eta\in I_\q$ satisfy
$\chi(\eta)=-1$. Then $R=\chi(\eta)\eta(R)=-R$, so $2R=0$. On $A[2]$,
the twisted action agrees with the original one, so
$A^\chi(K_\q)[2]=X_\q$. By Lemma~\ref{4torsion} applied to $A^\chi$,
the natural map $X_\q\to A^\chi(K_\q)/2A^\chi(K_\q)$ is an isomorphism,
and this proves (i). 

For (ii), let $R\in X_\q$, and choose $R'\in A[4]$ with $2R'=R$. The class
$\delta_\q^\chi(R)$ is represented by $s\mapsto\chi(s)s(R')-R'$, whose
value at $\eta$ is $-2R'=R$. Two cocycles representing the same class
differ by $s\mapsto sQ-Q$ for some $Q\in A[2]$, and this coboundary
vanishes at $\eta$. Together with (i), this proves the first assertion of (ii).
If the class of $c$ is unramified, then the class of $c|_{I_\q}$ in $H^1(I_\q,A[2]) = \Hom(I_\q, A[2])$ vanishes, i.e., $c|_{I_\q} = 0$.

For (iii), let $F$ be a Frobenius element at $\q$.
Since $A[2]$ and $B[2]$ are unramified at $\q$, we have
$$
\Hu(K_\q,A[2])\simeq A[2]/(F-1)A[2],
\qquad
A(K_\q)[2]=A[2]^F,
$$
and similarly for $B$. By the rank-nullity theorem,
$$
\dim_{\F_2}A[2]/(F-1)A[2]=\dim_{\F_2}A[2]^F.
$$
Moreover, the perfect $G_K$-equivariant Weil pairing induces
an isomorphism
$$
B[2]^F\simeq\Hom(A[2]/(F-1)A[2],\mu_2).
$$
This proves (iii).
Finally, (iv) follows from Proposition \ref{ramunr} and \eqref{eq:intersection}. 
\end{proof}

\begin{lem}\label{oddorder}
Let $\bar\omega\in\Gal(L/K)$ be an element of odd order. Then
$$
A[2]=A[2]^{\bar\omega}\oplus(\bar\omega-1)A[2],
$$
and the Weil pairing restricts to a perfect pairing between
$A[2]^{\bar\omega}$ and $B[2]^{\bar\omega}$. In particular,
$\dim_{\F_2}A[2]^{\bar\omega}=\dim_{\F_2}B[2]^{\bar\omega}$.
\end{lem}

\begin{proof}
Let $e$ be the order of $\bar\omega$, and put
$\pi=\sum_{i=0}^{e-1}\bar\omega^{\,i}\in\mathrm{End}(A[2])$. Then
$\pi(A[2])\subseteq A[2]^{\bar\omega}$, and $\pi$ acts on
$A[2]^{\bar\omega}$ as multiplication by $e$, which is the identity
since $e$ is odd. Hence $\pi$ is a projection onto $A[2]^{\bar\omega}$.
Its kernel contains $(\bar\omega-1)A[2]$, and both spaces have dimension
$\dim_{\F_2}A[2]-\dim_{\F_2}A[2]^{\bar\omega}$. This proves the
decomposition. The same argument applies to $B[2]$.

Let $x\in A[2]^{\bar\omega}$ and $y\in B[2]$. The Galois invariance of
the Weil pairing gives
$\langle x,\bar\omega y\rangle_{\weil}
=\langle\bar\omega^{-1}x,y\rangle_{\weil}
=\langle x,y\rangle_{\weil}$.
Thus $A[2]^{\bar\omega}$ is orthogonal to $(\bar\omega-1)B[2]$. If
$x\in A[2]^{\bar\omega}$ is orthogonal to $B[2]^{\bar\omega}$, then $x$
is orthogonal to $B[2]=B[2]^{\bar\omega}\oplus(\bar\omega-1)B[2]$, so
$x=0$. By symmetry, the restricted pairing is perfect.
\end{proof}

\begin{lem} \label{cftlemma}
Let $\Sigma$ be a finite set of places of $K$ containing all infinite
places and satisfying $\mathrm{Pic}(\O_{K,\Sigma})=0$. Then the image of the
restriction map, defined using local reciprocity,
$$
\Hom(G_K,\mu_2)\longrightarrow
\prod_{v\in\Sigma}\Hom(K_v^\times,\mu_2)\times
\bigoplus_{v\notin\Sigma}\Hom(\O_v^\times,\mu_2),
$$
consists of the tuples $((\phi_v)_{v\in\Sigma},(\psi_v)_{v\notin\Sigma})$
satisfying
$$
\prod_{v\in\Sigma}\phi_v(b)\prod_{v\notin\Sigma}\psi_v(b)=1
\qquad\text{for every } b\in\O_{K,\Sigma}^\times.
$$
\end{lem}
\begin{proof}
Since $\mathrm{Pic}(\O_{K,\Sigma})=0$, global class field theory
identifies $\Hom(G_K,\mu_2)$ with the character group of
$$
\left(\prod_{v\in\Sigma}K_v^\times\times
\prod_{v\notin\Sigma}\O_v^\times\right)\big/\O_{K,\Sigma}^\times.
$$
It is clear that the image is as stated. 
\end{proof}

We use the following parity theorem of Morgan.

\begin{thm}[{\cite[Theorem~10.12]{morgan}}]\label{parity}
Let $A$ be a principally polarized abelian variety over a number field
$K$, and let $\chi$ be a nontrivial quadratic character of $K$ with
associated quadratic extension $K_\chi/K$. Then
$$
r_2(A^\chi)-r_2(A)
\equiv\sum_v\dim_{\F_2}A(K_v)/N_{K_{\chi,w}/K_v}A(K_{\chi,w})
\pmod 2,
$$
where $v$ runs over all places of $K$, and $w$ is a place of $K_\chi$
above $v$. By \eqref{defh}, the summand at $v$ is $h_v(\chi_v)$.
\end{thm}

For elliptic curves, this is Kramer's theorem
\cite[Theorem~1]{kramer81}. For
Jacobians of odd degree hyperelliptic curves, it was proved by Yu
\cite[Theorem 5.11]{yuhyperelliptic}. The local term $h_v(\chi_v)$ at $v$ vanishes if $v$ splits in
$K_\chi$. It also vanishes if $v\nmid2\infty$ is unramified in $K_\chi$
and $A$ has good reduction at $v$, since the norm map is then surjective
\cite[Corollary~4.4]{mazurtower}. Thus only finitely many terms on the right hand side are nonzero.
At a prime $\q\nmid2$ of good
reduction that ramifies in $K_\chi$, it equals
$\dim_{\F_2}A(K_\q)[2]$ by Lemma~\ref{local}(iv). 
We record the following special case for later use.

\begin{cor}\label{cor:parity_specialcase}
Let $A$ and $\chi$ be as in Theorem~\ref{parity}.
Let $\Sigma$ be a finite set of places of $K$ containing all infinite
places, all primes above $2$, and all primes of bad reduction for $A$.
Let $\q$ be a prime of $K$ outside $\Sigma$.
Suppose that $\chi_v=1_v$ for every $v\in\Sigma$, that $\chi_\q$ is
ramified, and that $\chi_\p$ is unramified for every prime
$\p\notin\Sigma\cup\{\q\}$. Then
\[
r_2(A^\chi)-r_2(A)\equiv\dim_{\F_2}A(K_\q)[2]\pmod{2}.
\]
\end{cor}

\section{Comparing Cassels--Tate pairings under quadratic twists}\label{sec3}
From now on, we regard the values of the Weil pairing and Cassels--Tate
pairing as elements of $\Z/2\Z$, via the identifications
$\mu_2\simeq\Z/2\Z$ and $\frac12\Z/\Z\simeq\Z/2\Z$.
Quadratic characters are written multiplicatively, with values
in $\{\pm1\}$, unless explicitly stated otherwise. For a discrete
$G_K$-module $M$, we write $C^i(K,M)$ for the group of continuous
$i$-cochains of $G_K$ with values in $M$, $Z^i(K,M)$ for its
subgroup of $i$-cocycles, and $\partial$ for the coboundary map.

For the definition and basic properties of the Cassels--Tate pairing,
see \cite[Sections~3 and~12.2]{poonen}.
We follow the cochain calculation in the proof of \cite[Theorem 3.2]{governing}, keeping track of the Galois action when the 2-torsion is not rational. For principally polarized abelian varieties, a formula of the same shape as \eqref{eqcomparison} is given in \cite[Definition 5.6 and Lemma 5.8]{morgan}.
For other descriptions of the
sum of the two pairings on common Selmer classes, see
\cite[Section 8.2]{MorganSmithField} and \cite[Section 3]{MorganKummer}.

Let $A/K$ be an abelian variety and let $B$ be its dual.
We have a natural inclusion
$$
\Sel_2(A/K)\subset H^1(K,A[2]).
$$
Let $a\in\Sel_2(A/K)$ and $b\in\Sel_2(B/K)$.
Choose cocycle representatives for $a$ and $b$, denoted
by the same letters. The cup product induced by the Weil pairing
$\langle\, ,\,\rangle_{\weil}:A[2]\times B[2]\to\mu_2$ is given by
$$
(a\cup b)(\sigma,\tau)
=\langle a(\sigma),\sigma b(\tau)\rangle_{\weil}.
$$

Then $a\cup b=0$ in $\Br(K)[2]$.
Indeed, $a_v$ lies in the image of $A(K_v)/2A(K_v)$
and $b_v$ lies in the image of $B(K_v)/2B(K_v)$.
Since the two Kummer images are orthogonal complements
under the cup-product pairing
$$
H^1(K_v,A[2])\times H^1(K_v,B[2])
\too\Br(K_v)[2],
$$
we have $(a\cup b)_v=0$ for every place $v$ of $K$.
The injectivity of
$\Br(K)\to\bigoplus_v\Br(K_v)$ implies that
$a\cup b=0$ in $\Br(K)[2]$.

Let $K_s$ denote a separable closure of $K$. The sequence
$$
H^1(K,K_s^\times)\too H^2(K,\mu_2)
\too H^2(K,K_s^\times)
$$
is exact, and $H^1(K,K_s^\times)=0$.
Hence there is a $1$-cochain
$f=f_{a,b}:G_K\to\mu_2$ such that
$$
\partial f=a\cup b.
$$
We choose such a cochain for every
$a\in\Sel_2(A/K)$ and $b\in\Sel_2(B/K)$
before choosing a quadratic character $\chi$.
Here, as above, we use the same notation for Selmer classes
and their chosen cocycle representatives.

Choose $x_1\in C^1(K,A[4])$ with $2x_1=a$.
The equality $2\partial x_1=\partial a=0$ shows that
$\partial x_1\in Z^2(K,A[2])$. Since $K$ is a number field,
$H^3(K,K_s^\times)=0$.
Thus
$$
\partial x_1\cup b=\partial\epsilon_1
$$
for some $\epsilon_1\in C^2(K,K_s^\times)$.
For each place $v$, the local Selmer condition allows us to choose
$R_v\in A(\overline{K_v})$ such that $2R_v \in A(K_v)$ and
\[
a_v(\sigma)=\sigma R_v-R_v \qquad (\sigma\in G_{K_v}).
\]
Choose $Q_v\in A(\overline{K_v})$ with $2Q_v=R_v$ and define
\[
y_{v,1}(\sigma):=\sigma Q_v-Q_v.
\]
Since $2R_v$ is $K_v$-rational, $y_{v,1}$ takes values in $A[4]$.
Thus $y_{v,1}\in Z^1(K_v,A[4])$ and $2y_{v,1}=a_v$ as cocycles.
Recall that $\langle a,b\rangle_A$ denotes the value of the
Cassels--Tate pairing on the images of $a$ and $b$ in
$\Sha(A/K)[2]$ and $\Sha(B/K)[2]$, respectively. With $\inv_v:\Br(K_v)\to\Q/\Z$ the local invariant map,
the cochain formula gives
$$
\langle a,b\rangle_A
=
\sum_v\inv_v
\bigl((x_{1,v}-y_{v,1})\cup b_v-\epsilon_{1,v}\bigr).
$$
Keeping the classes $a\in\Sel_2(A/K)$ and $b\in\Sel_2(B/K)$ fixed,
let $\chi=\chi_d$ be a quadratic character for which we also have
$$
a\in\Sel_2(A^\chi/K),
\qquad
b\in\Sel_2(B^\chi/K).
$$
Let $\phi:A\too A^d$ be the
$K(\sqrt d)$-isomorphism defining the twist.
We identify $B^d$ with $(A^d)^\vee$ and use
$$
\phi_B=(\phi^\vee)^{-1}:B\too B^d
$$
on the dual varieties.
These maps induce the canonical identifications
of the corresponding $2$-torsion modules and preserve
the Weil pairing.

Put $x_2=\phi x_1$, so that $2x_2=a$.
For each place $v$, apply the same construction to $A^d$ to obtain
$y_{v,2}\in Z^1(K_v,A^d[4])$ with $2y_{v,2}=a_v$.
We seek $\epsilon_2$ satisfying
$$
\partial(\epsilon_1-\epsilon_2)
=(\phi\partial x_1-\partial(\phi x_1))\cup b.
$$
We compute
\begin{align*}
(\phi\partial x_1-\partial(\phi x_1))(\sigma,\tau) &=
\phi\bigl(\sigma x_1(\tau)-x_1(\sigma\tau)+x_1(\sigma)\bigr)
- \bigl(\sigma\phi x_1(\tau)-\phi x_1(\sigma\tau)
+\phi x_1(\sigma)\bigr)\\
&=(\phi\sigma-\sigma\phi)x_1(\tau)\\
&=
\begin{cases}
\phi\bigl(\sigma a(\tau)\bigr),
  &\text{if }\sigma(\sqrt d)=-\sqrt d,\\
0,&\text{otherwise}.
\end{cases}
\end{align*}
Under the canonical identification $A^d[2]\cong A[2]$,
the expression in the first case is $\sigma a(\tau)$.
Thus
\begin{equation}\label{diffofctp}
\phi\partial x_1-\partial(\phi x_1)=\chi_d\cup a,
\end{equation}
where $\chi_d$ is written additively and
$$
(\chi_d\cup a)(\sigma,\tau)
=\chi_d(\sigma)\,\sigma a(\tau).
$$
The cup product is induced by the scalar pairing
$\F_2\times A[2]\to A[2]$.
Taking
$$
\epsilon_2=\epsilon_1-\chi_d\cup f,
$$
we obtain
$$
\partial\epsilon_2=\partial x_2\cup b.
$$
Here $\chi_d\cup f$ uses multiplication
$\F_2\times\F_2\to\F_2=\mu_2$, followed by the
inclusion into $K_s^\times$.
As usual, cochains with values in $K_s^\times$
are also written additively.

We write $\langle a,b\rangle_\chi$ for the value of the Cassels--Tate
pairing for $A^\chi$ on the images of $a$ and $b$ in
$\Sha(A^\chi/K)[2]$ and $\Sha(B^\chi/K)[2]$, respectively.
Applying the same formula to $A^\chi$, we have
\[
\langle a,b\rangle_\chi
=\sum_v \inv_v\bigl(
  (x_{2,v}-y_{v,2})\cup b_v-\epsilon_{2,v}
\bigr).
\]
Subtracting this from the formula for $\langle a,b\rangle_A$ and
identifying $x_{1,v}-y_{v,1}\in C^1(K_v,A[2])$ with its image under
$\phi$ by compatibility of the Weil pairings, we obtain
\begin{equation}\label{eqcomparison}
\begin{aligned}
&\langle a,b\rangle_A-\langle a,b\rangle_\chi \\
&\quad=
\sum_v \inv_v\Bigl(
  \bigl(\phi(x_{1,v}-y_{v,1})-(x_{2,v}-y_{v,2})\bigr)\cup b_v
  +\epsilon_{2,v}-\epsilon_{1,v}
\Bigr) \\
&\quad=
\sum_v \inv_v\bigl(
  (y_{v,2}-\phi y_{v,1})\cup b_v
  +\epsilon_{2,v}-\epsilon_{1,v}
\bigr) \\
&\quad=
\sum_v \inv_v\bigl(
  (y_{v,2}-\phi y_{v,1})\cup b_v
  +\chi_{d,v}\cup f_v
\bigr).
\end{aligned}
\end{equation}
The second equality uses $x_2=\phi x_1$.
For the last equality, recall that
$\epsilon_2-\epsilon_1=-\chi_d\cup f=\chi_d\cup f$,
since $\chi_d\cup f$ takes values in $\mu_2$ and we are
using additive notation.
For each $v$, the expression inside $\inv_v$ in the final sum is a
$\mu_2$-valued $2$-cocycle, although its two summands need not
be cocycles individually. Since both pairings take values in
$\frac12\Z/\Z$, we may reverse the order of subtraction on the
left-hand side of \eqref{eqcomparison}.

Recall that $L=K(A[2],B[2])$. Since $G_L$ acts trivially on
$A[2]$ and $B[2]$, the restrictions of $a$ and $b$ to $G_L$
are homomorphisms. Let $L_{a,b}$ be the fixed field of
$$
H_{a,b}
=\ker\bigl(a|_{G_L}\bigr)\cap\ker\bigl(b|_{G_L}\bigr).
$$
The subgroup $H_{a,b}$ is normal in $G_K$.
Indeed, for $h\in H_{a,b}$ and $g\in G_K$,
the cocycle relation gives
$$
\begin{aligned}
a(ghg^{-1})
&=a(g)+g a(h)+gh\,a(g^{-1})\\
&=a(g)+g a(g^{-1})=0
\end{aligned}
$$
and similarly $b(ghg^{-1})=0$.
Thus $L_{a,b}/K$ is a finite Galois extension,
and $a$ and $b$ factor through $\Gal(L_{a,b}/K)$.

Since $f$ is continuous and $\mu_2$ is finite,
$f$ factors through a finite Galois quotient of $G_K$.
Choose a finite Galois extension $M_0/K$ containing
$L_{a,b}$ through which $f$ factors, and put
$$
G=\Gal(M_0/K),
\qquad
N=\Gal(M_0/L_{a,b}).
$$
For $n\in N$ and $g\in G$, we have
$$
f(n)+f(g)-f(ng)
=
\langle a(n),n b(g)\rangle_{\weil}
=0
$$
and
$$
f(g)+f(n)-f(gn)
=
\langle a(g),g b(n)\rangle_{\weil}
=0.
$$
Hence
$$
f(ng)=f(n)+f(g),
\qquad
f(gn)=f(g)+f(n),
$$
and $f|_N:N\to\mu_2$ is a homomorphism.
Since $N$ is normal in $G$, these equalities give
$$
f(gng^{-1})+f(g)
=f(gn)
=f(g)+f(n).
$$
Thus $f(gng^{-1})=f(n)$.

Put $N_1=\ker(f|_N)$.
Then $N_1$ is normal in $G$, and $f(gn)=f(g)$
for every $n\in N_1$.
Therefore $f$ factors through $G/N_1$.
The fixed field
$$
M_{a,b}=M_0^{N_1}
$$
is Galois over $K$ and satisfies
$$
[M_{a,b}:L_{a,b}]=[N:N_1]\leq2.
$$

Since $G_K$ acts trivially on $\mu_2$ and $2f_{a,b}(\tau)=0$,
the coboundary formula gives, for every $\tau\in G_K$,
\begin{equation}\label{eqsquare}
f_{a,b}(\tau^2)
=(\partial f_{a,b})(\tau,\tau)
=\langle a(\tau),\tau b(\tau)\rangle_{\weil}.
\end{equation}
In particular, if $\tau\in G_L$, then
$$
f_{a,b}(\tau^2)
=\langle a(\tau),b(\tau)\rangle_{\weil}.
$$

For $\tau\in G_L$ and $g\in G_K$, the cocycle identity gives
$a(g\tau g^{-1})=g a(\tau)$ and $b(g\tau g^{-1})=g b(\tau)$.
Thus the $G_K$-equivariance of the Weil pairing gives
$f_{a,b}(g\tau^2g^{-1})=f_{a,b}(\tau^2)$.

\subsection{Auxiliary data and admissible primes}
Put $S=\Sel_2(A/K)$ and $T=\Sel_2(B/K)$, and choose $f_{a,b}$ and the
fields $L_{a,b}\subseteq M_{a,b}$ as above for every
$(a,b)\in S\times T$. Let $\Sigma$ be a finite set of places of $K$
containing
\begin{itemize}
 \item all infinite places and all primes above $2$;
 \item all primes where $A$ has bad reduction;
 \item finitely many primes whose classes generate the ideal class group of $K$;
 \item all primes ramified in $M_{a,b}/K$ for some $(a,b)\in S\times T$.
\end{itemize}
In particular, $\mathrm{Pic}(\O_{K,\Sigma})=0$, and every $f_{a,b}$ is
unramified outside $\Sigma$, meaning that
$f_{a,b}|_{G_{K_v}}$ factors through $G_{K_v}/I_v$ for every $v\notin\Sigma$. Let $L_S$ and $L_T$ be the fixed fields of
$$
\bigcap_{a\in S}\ker(a|_{G_L})
\quad\text{and}\quad
\bigcap_{b\in T}\ker(b|_{G_L}),
$$
respectively. As for $H_{a,b}$, these subgroups are normal in $G_K$. Put
$$
F:=L_SL_T\,L(A[4],B[4])\,K\bigl(\sqrt{\O_{K,\Sigma}^{\times}}\bigr),
\qquad
M:=F\prod_{(a,b)\in S\times T}M_{a,b}.
$$
Then $M/K$ is a finite Galois extension, and every $a\in S$, every
$b\in T$, and every $f_{a,b}$ factor through $\Gal(M/K)$. We regard them
as functions on $\Gal(M/K)$. We call $(\Sigma,M)$ \emph{auxiliary data}
for $A$. When we apply the results of this section to a quadratic twist
of $A$, we use auxiliary data constructed in the same way for that
twist.

\begin{lem}\label{twogroup}
Every element of $\Gal(M/L)$ has order dividing $4$. In particular,
$\Gal(M/L)$ is a $2$-group.
\end{lem}

\begin{proof}
Since $G_L$ acts trivially on $A[2]$ and $B[2]$, the restrictions to
$G_L$ of the classes in $S$ and $T$ are homomorphisms. Hence $L_S/L$ and
$L_T/L$ are Boolean extensions, i.e., Galois extensions whose Galois groups are elementary abelian $2$-groups. 
By \cite[Lemma 1.8]{2snc}, $L(A[4])/L$ and $L(B[4])/L$ are Boolean extensions. 
Hence $F/L$ is Boolean. For $(a,b)\in S\times T$, we have
$L_{a,b}\subseteq L_SL_T\subseteq F$ and $[M_{a,b}:L_{a,b}]\leq2$. Thus
$FM_{a,b}/F$ is Galois of degree at most $2$, and $M/F$ is Boolean. If
$x\in\Gal(M/L)$, then $x^2\in\Gal(M/F)$, and therefore $x^4=1$.
\end{proof}

\begin{defn}\label{admissible}
An \emph{admissible triple} for $A$, with respect to auxiliary data
$(\Sigma,M)$, consists of an element $\tau\in\Gal(M/L)$, an element
$\omega\in\Gal(M/K)$ of odd order that commutes with $\tau^2$, and a
prime $\q\notin\Sigma$ that is unramified in $M$, together with a
decomposition group $G_{K_\q}\subseteq G_K$ at $\q$ whose arithmetic Frobenius
elements map to
$$
\sigma:=\tau^2\omega
$$
in $\Gal(M/K)$. We write $I_\q\subseteq G_{K_\q}$ for the inertia
subgroup.
\end{defn}

Given $\tau$ and $\omega$ as in Definition~\ref{admissible}, the
Chebotarev density theorem gives infinitely many primes $\q\notin\Sigma$,
unramified in $M$, such that $\Frob(v|q)=\sigma$ for some prime $v$ of $M$
above $\q$, where $\Frob(v|q)\in\Gal(M/K)$ denotes the arithmetic Frobenius element.
Choosing a decomposition group at a prime of $\bar K$ above
$v$, we obtain infinitely many admissible triples $(\tau,\omega,\q)$.

\begin{lem}\label{frobprime}
Let $(\tau,\omega,\q)$ be an admissible triple, let $e$ be the order of
$\omega$, and let $K_\q'$ be the unramified extension of $K_\q$ of
degree $e$.
\begin{enumerate}
\item Every element of $\O_{K,\Sigma}^\times$ is a square in $K_\q$.
\item We have $A(K_\q)[2]=A[2]^\omega$ and $B(K_\q)[2]=B[2]^\omega$.
\item Every $a\in S$ and every $b\in T$ vanish on $G_{K_\q'}$. In
particular, $\loc_\q(S)=\loc_\q(T)=0$.
\end{enumerate}
\end{lem}

\begin{proof}
(i) The group $\Gal\left(K\left(\sqrt{\O_{K,\Sigma}^\times}\right)/K\right)$ is Boolean. Hence
$\tau^2$ and the odd-order element $\omega$ restrict trivially to
$K\left(\sqrt{\O_{K,\Sigma}^\times}\right)$, and so does $\sigma$. Thus $\q$ splits
completely in $K(\sqrt{\O_{K,\Sigma}^\times})$.

(ii) The group $G_{K_\q}$ acts on $A[2]$ and $B[2]$ through its image in
$\Gal(L/K)$, which is generated by the image of $\sigma$. Since
$\tau\in\Gal(M/L)$, this image equals the image of $\omega$.

(iii) By Lemma~\ref{twogroup}, $\tau^2$ has order $1$ or $2$. Since
$\tau^2$ and $\omega$ commute, we have $\sigma^e=\tau^{2e}$, and the
image of $G_{K_\q'}$ in $\Gal(M/K)$ is the subgroup generated by
$\sigma^e$. Since $a|_{\Gal(M/L)}$ is a homomorphism,
$a(\sigma^{ej})=a(\tau^{2ej})=2ej\,a(\tau)=0$ for every $j$. Hence $a$
vanishes on $G_{K_\q'}$, and similarly for $b$. Since
$[K_\q':K_\q]=e$ is odd, restriction from $K_\q$ to $K_\q'$ is injective
on $H^1(K_\q,A[2])$ and $H^1(K_\q,B[2])$. Hence the local
cohomology classes of $a$ and $b$ vanish over $K_\q$.
\end{proof}

\begin{lem}\label{localterm}
Let $\chi\in\Hom(G_K,\mu_2)$, let
$a\in S\cap\Sel_2(A^\chi/K)$ and $b\in T\cap\Sel_2(B^\chi/K)$, and put
$f=f_{a,b}$. By \eqref{eqcomparison},
$$
\langle a,b\rangle_\chi-\langle a,b\rangle_A=\sum_v\inv_v([D_v]),
\qquad
D_v=(y_{v,2}-\phi y_{v,1})\cup b_v+\chi_v\cup f_v.
$$
\begin{enumerate}
\item If $\chi_v=1_v$, or if $v\notin\Sigma$ and
$\chi_v$ is unramified, then $\inv_v([D_v])=0$.
\item If $(\tau,\omega,\q)$ is an admissible triple and $\chi_\q$ is
ramified, then $\inv_\q([D_\q])=\langle a(\tau),b(\tau)\rangle_{\weil}$.
\end{enumerate}
Consequently, suppose that $\chi_v=1_v$ for every $v\in\Sigma$ and that
$\q_1,\ldots,\q_r$ are the primes outside $\Sigma$ at which $\chi$ is
ramified. If $(\tau_i,\omega_i,\q_i)$ is an admissible triple for each
$i$, then
$$
\langle a,b\rangle_\chi
=\langle a,b\rangle_A
+\sum_{i=1}^r\langle a(\tau_i),b(\tau_i)\rangle_{\weil}.
$$
\end{lem}

\begin{proof}
(i) If $\chi_v$ is trivial, then $\phi$ is defined
over $K_v$, so we may take $y_{v,2}=\phi y_{v,1}$. Hence $D_v=0$.
Suppose that $v\notin\Sigma$ and that $\chi_v$ is unramified.
Then $A$ and $A^\chi$ both have good reduction at $v\nmid2$.
For $i=1,2$, write $y_{v,i}(\sigma)=\sigma Q_{v,i}-Q_{v,i}$
as above. Since inertia acts trivially on the residue field of
$\overline{K_v}$, the points $\iota Q_{v,i}$ and $Q_{v,i}$
have the same reduction for every $\iota\in I_v$.
Since reduction is injective on $4$-torsion, it follows that
$y_{v,i}(\iota)=0$.
It follows that both $y_{v,1}$ and $y_{v,2}$ factor through $G_{K_v}/I_v$.
Since $b_v$, $\chi_v$, and $f_v$ factor through the same quotient,
so does the $2$-cocycle $D_v$. Now $H^2(K_v^{\ur}/K_v,\mu_2)=0$,
which gives $\inv_v([D_v])=0$.

(ii) Let $e$ be the order of $\omega$, and let $K_\q'$ be as in
Lemma~\ref{frobprime}. By Lemma~\ref{frobprime}(iii), $a$ and $b$ vanish
on $G_{K_\q'}$. Hence the restriction of $D_\q$ to $G_{K_\q'}$ is
$\chi\cup f$. Since $\partial f=a\cup b$ vanishes on $G_{K_\q'}$, the
restriction of $f$ to $G_{K_\q'}$ is a homomorphism. It is unramified,
because $f$ factors through $\Gal(M/K)$ and $\q$ is unramified in $M$.
Its value at a Frobenius element of $K_\q'$ is $f(\sigma^e)=f(\tau^{2e})$.
Write $\chi=\chi_d$. The character $\chi_\q$ is ramified and $\q\nmid2$,
so $d$ has odd valuation in $K_\q$ and hence in $K_\q'$. 
By local reciprocity, under the identification
$\frac12\Z/\Z\simeq\F_2$, we have
$$
\inv_{K_\q'}\bigl(\res_{K_\q'/K_\q}[D_\q]\bigr)
=\inv_{K_\q'}\bigl(
  \chi|_{G_{K_\q'}}\cup f|_{G_{K_\q'}}\bigr)
=\ord_{K_\q'}(d)\,f(\sigma^e)
=f(\sigma^e)=f(\tau^{2e}).
$$
Here, the second equality follows from \cite[Corollary~7.2.13]{NSW}
and the fact that $f|_{G_{K_\q'}}$ is unramified.
Since $[K_\q':K_\q]=e$ is odd and $[D_\q]\in\Br(K_\q)[2]$, we have
$$
\inv_\q([D_\q])
=e\,\inv_\q([D_\q])
=\inv_{K_\q'}\bigl(\res_{K_\q'/K_\q}[D_\q]\bigr).
$$
Finally, \eqref{eqsquare} applied to $\tau^e\in\Gal(M/L)$ gives
$$
f(\tau^{2e})
=\langle a(\tau^e),\tau^e b(\tau^e)\rangle_{\weil}
=\langle e\,a(\tau),e\,b(\tau)\rangle_{\weil}
=\langle a(\tau),b(\tau)\rangle_{\weil},
$$
since $\tau^e$ acts trivially on $B[2]$ and $a$ and $b$ restrict to
homomorphisms on $\Gal(M/L)$.

The last assertion follows from (i) and (ii).
\end{proof}

\subsection{The twisting proposition}
The following proposition is the basic step in all our constructions.

\begin{prop}\label{twist}
Let $\tau\in\Gal(M/L)$, and let $\omega\in\Gal(M/K)$ be an element of
odd order that commutes with $\tau^2$. Put
$$
X:=A[2]^{\omega},\qquad X':=B[2]^{\omega}.
$$
Then there are infinitely many admissible triples $(\tau,\omega,\q)$
with the following property. There is a quadratic character $\chi$ such
that $\chi_v=1_v$ for $v\in\Sigma$, $\chi_\q$ is ramified, and $\chi_\p$
is unramified for $\p\notin\Sigma\cup\{\q\}$; moreover, for every
$\eta\in I_\q$ with $\chi(\eta)=-1$, the following hold.
\begin{enumerate}
\item $\loc_\q(S)=\loc_\q(T)=0$, $A(K_\q)[2]=X$ and $B(K_\q)[2]=X'$.
\item $S\subseteq\Sel_2(A^\chi/K)\subseteq\Sel_2(A/K)^\q$ and
$\dim_{\F_2}\Sel_2(A/K)^\q=r_2(A)+\dim_{\F_2}X$. The same holds for
$B$ and $T$.
\item We have $c(\eta)=0$ for every $c\in S$. The map $c\mapsto c(\eta)$
induces an injective homomorphism
$$
\Sel_2(A^\chi/K)/S\longrightarrow X,
$$
which sends the class of $\delta_2^\chi(P)$ to $P$ for every
$P\in A(K)[2]$. In particular, $\delta_2^\chi$ is injective on
$A(K)[2]$, $S\cap\delta_2^\chi(A(K)[2])=0$, and
$r_2(A^\chi)\geq r_2(A)+m(A)$. The same holds for $B$, $T$ and $X'$.
\item For all $a\in S$ and $b\in T$,
$$
\langle a,b\rangle_\chi
=\langle a,b\rangle_A+\langle a(\tau),b(\tau)\rangle_{\weil}.
$$
\item If $A(K)[2]=A[2]$, then
$$
\Sel_2(A^\chi/K)=S\oplus\delta_2^\chi(A[2])=\Sel_2(A/K)^\q,
\qquad
\Sel_2(B^\chi/K)=T\oplus\delta_2^\chi(B[2])=\Sel_2(B/K)^\q.
$$
\end{enumerate}
Distinct primes $\q$ give distinct characters $\chi$.
\end{prop}

\begin{proof}
Let $(\tau,\omega,\q)$ be an admissible triple. As noted above,
there are infinitely many choices for $\q$ with $\tau$ and $\omega$ fixed. Choose
$$
\psi \in \prod_{v \in \Sigma} \Hom(K_v^\times, \mu_2) \times
\prod_{v \notin \Sigma} \Hom(\O_v^\times, \mu_2)
$$
such that $\psi_v=1_v$ for $v\in\Sigma$, $\psi_\q$ is nontrivial, and
$\psi_\p$ is trivial for $\p\notin\Sigma\cup\{\q\}$. 
By Lemma~\ref{frobprime}(i), every element of
$\O_{K,\Sigma}^\times$ is a square in $K_\q$. 
It follows that $\psi_\q(u)=1$ for every $u\in\O_{K,\Sigma}^\times$. By Lemma~\ref{cftlemma}, there exists a character $\chi\in\Hom(G_K,\mu_2)$
such that $\chi_w=\psi_w$ for $w\in\Sigma$ and
$\chi_w|_{\mathcal O_w^\times}=\psi_w$ for $w\notin\Sigma$. Distinct primes $\q$ give distinct characters, since $\q$ is
the only prime outside $\Sigma$ at which $\chi$ is ramified.

(i) This is Lemma~\ref{frobprime}(ii) and (iii).

(ii) For $v\in\Sigma$, the character $\chi_v$ is trivial. For
$\p\notin\Sigma\cup\{\q\}$, Proposition~\ref{localcond} gives
$\gamma_\p(\chi_\p)=\gamma_\p(1_\p)$. Hence
$$
\Sel_2(A/K)_\q\subseteq\Sel_2(A^\chi/K)\subseteq\Sel_2(A/K)^\q,
$$
and $\Sel_2(A/K)_\q=S$ by (i). By (i), Theorem~\ref{dual},
Proposition~\ref{localcond} for $B$, and Lemma~\ref{local}(iii),
$$
\dim_{\F_2}\Sel_2(A/K)^\q-r_2(A)
=\dim_{\F_2}\gamma_\q^B(1_\q)
=\dim_{\F_2}\Hu(K_\q,B[2])
=\dim_{\F_2}X.
$$
The argument for $B$ is the same.

(iii) Since $L/K$ is unramified at $\q$, we have $I_\q\subseteq G_L$.
Hence the value $c(\eta)$ of a cocycle $c$ depends only on its class. If
$c\in S$, then $c_\q=0$, so $c(\eta)=0$ by Lemma~\ref{local}(ii). Let
$c\in\Sel_2(A^\chi/K)$. Then $c_\q\in\gamma_\q(\chi_\q)$, so
Lemma~\ref{local}(ii) gives $c(\eta)\in X$ and
$c_\q=\delta_\q^\chi(c(\eta))$. If $c(\eta)=0$, then $c_\q=0$, so
$c\in\Sel_2(A/K)_\q=S$. Thus $c\mapsto c(\eta)$ induces an injective
homomorphism $\Sel_2(A^\chi/K)/S\to X$. For $P\in A(K)[2]$, the
restriction of $\delta_2^\chi(P)$ to $G_{K_\q}$ represents
$\delta_\q^\chi(P)$, so $\delta_2^\chi(P)(\eta)=P$ by
Lemma~\ref{local}(ii). The remaining assertions follow. The argument for
$B$ is the same.

(iv) This follows from Lemma~\ref{localterm}, since $a\in S$ and
$b\in T$ lie in $\Sel_2(A^\chi/K)$ and $\Sel_2(B^\chi/K)$ by (ii).

(v) Suppose that $A(K)[2]=A[2]$. The Weil pairing gives a
$G_K$-equivariant isomorphism $B[2]\simeq\Hom(A[2],\mu_2)$. Thus
$G_K$ acts trivially on $B[2]$, so $X=A[2]$ and $X'=B[2]$. By (iii), the subspace
$S\oplus\delta_2^\chi(A[2])$ of $\Sel_2(A^\chi/K)$ has dimension
$r_2(A)+2g$, which equals $\dim_{\F_2}\Sel_2(A/K)^\q$ by (ii). Since
$\Sel_2(A^\chi/K)\subseteq\Sel_2(A/K)^\q$, all three spaces coincide. The
argument for $B$ is the same.
\end{proof}

When $\omega=1$, the prime $\q$ splits completely in
$L(A[4],B[4])$, and $X=A[2]$. This case suffices for
Theorem~\ref{thm:general}. A nontrivial $\omega$ is used in
Theorem~\ref{thm:ppav} to make $X$ two-dimensional.

To iterate Proposition~\ref{twist}, we take $\tau$ to be an inertia
element at the previous twisting prime. The following lemma provides a
compatible choice of $\omega$.

\begin{lem}\label{nextpair}
Let $(\tau,\omega,\q)$ and $\chi$ be as in Proposition~\ref{twist}, let
$\eta\in I_\q$ satisfy $\chi(\eta)=-1$, and let $(\Sigma',M')$ be
auxiliary data for $A^\chi$. Then there is an element
$\omega'\in\Gal(M'/K)$ of odd order that commutes with the image of
$\eta^2$ in $\Gal(M'/K)$ and has the same image as $\omega$ in
$\Gal(L/K)$.
\end{lem}

\begin{proof}
Let $D\subseteq\Gal(M'/K)$ be the image of $G_{K_\q}$, and let
$I\subseteq D$ be the image of $I_\q$. Then $I$ is normal in $D$. Since
$L/K$ is unramified at $\q$, we have $I\subseteq\Gal(M'/L)$. By
Lemma~\ref{twogroup} for $A^\chi$, every element of $I$ has order
dividing $4$. Since $I$ is a $2$-group and $\q\nmid2$, the ramification
at $\q$ is tame, so $I$ is cyclic. Thus the image of $\eta^2$ is
trivial or is the unique element of order $2$ in $I$. In either case, it
is fixed under conjugation by every element of $D$.

Let $\Phi\in G_{K_\q}$ be a Frobenius element, and let $\varphi\in D$ be
its image. Write the order of $\varphi$ as $2^jk$ with $k$ odd, choose
an integer $t$ with $2^jt\equiv1\pmod k$, and put
$\omega':=\varphi^{2^jt}$. Then $\omega'\in D$ has odd order and
commutes with the image of $\eta^2$. The image of $\Phi$ in $\Gal(M/K)$
is $\sigma=\tau^2\omega$. Hence the image $\bar\varphi$ of $\varphi$ in
$\Gal(L/K)$ equals the image $\bar\omega$ of $\omega$, since
$\tau\in\Gal(M/L)$. The order of $\bar\omega$ is odd and divides
$2^jk$, so it divides $k$. Therefore the image of $\omega'$ in
$\Gal(L/K)$ is $\bar\omega^{\,2^jt}=\bar\omega$.
\end{proof}

\section{Growth from the rational \texorpdfstring{$2$}{2}-torsion}\label{sec4}

In this section, we prove Theorem~\ref{thm:general}. We keep the
notation of Sections~\ref{sec2} and~\ref{sec3}.

\begin{defn}\label{defrho}
Let $\rho(A)$ be the rank of the pairing
$$
A(K)[2]\times B(K)[2]\longrightarrow\Z/2\Z,
\qquad
(P,Q)\longmapsto\langle P,Q\rangle_{\weil}.
$$
\end{defn}

We have $\rho(A)\leq\min\{m(A),m(B)\}\leq2g$, and $\rho(A)=2g$ if and
only if $A(K)[2]=A[2]$. Indeed, the perfect $G_K$-equivariant Weil
pairing identifies $B[2]$ with $\Hom(A[2],\mu_2)$, and $G_K$ acts
trivially on $\mu_2$. Thus $A(K)[2]=A[2]$ also gives $B(K)[2]=B[2]$.
Suppose that $\lambda\colon A\to B$ is a
principal polarization defined over $K$. Then $\lambda$ maps $A(K)[2]$
isomorphically onto $B(K)[2]$, and the pairing
$$
A[2]\times A[2]\longrightarrow\Z/2\Z,
\qquad
(P,P')\longmapsto\langle P,\lambda(P')\rangle_{\weil}
$$
is alternating by \cite[\S20, proof of Theorem~1]{mumfordAV}. 
Hence $\rho(A)$ is the rank
of an alternating form on $A(K)[2]$. In particular, $\rho(A)$ is even,
and $\rho(A)=0$ if $m(A)=1$. For an elliptic curve $E/K$, we have $\rho(E)=2$ if $E(K)[2]=E[2]$, and $\rho(E)=0$ otherwise.

\begin{thm}[=Theorem~\ref{thm:general}]\label{thm:general-body}
Let $A$ be an abelian variety of dimension $g$ over a number field $K$,
and let $B=A^\vee$. For every integer $n\geq1$, there are infinitely
many quadratic characters $\chi$ such that
\begin{align*}
r_2(A)+(n+1)\,m(A)&\leq r_2(A^\chi)\leq r_2(A)+2g(n+1),\\
r_2(B)+(n+1)\,m(B)&\leq r_2(B^\chi)\leq r_2(B)+2g(n+1),\\
c_2(A^\chi)&\geq c_2(A)+\rho(A)\,n.
\end{align*}
If $A(K)[2]=A[2]$, then these characters satisfy
$$
r_2(A^\chi)=r_2(A)+2g(n+1),
\qquad
r_2(B^\chi)=r_2(B)+2g(n+1),
\qquad
c_2(A^\chi)=c_2(A)+2gn.
$$
\end{thm}

\begin{proof}
We construct quadratic characters $\psi_1,\psi_2,\ldots$, primes
$\q_1,\q_2,\ldots$ and elements $\eta_1,\eta_2,\ldots$ inductively. For
$k\geq0$, put
$$
\chi_k:=\psi_1\cdots\psi_k,\quad
A_k:=A^{\chi_k},\quad
B_k:=B^{\chi_k},\quad
\hat S_k:=\Sel_2(A_k/K),\quad
\hat T_k:=\Sel_2(B_k/K),
$$
so that $\chi_0=1$, $\hat S_0=S$ and $\hat T_0=T$. Apply
Proposition~\ref{twist} to $A$ with $\tau=\omega=1$. This gives $\psi_1$
and $\q_1$. Choose $\eta_1\in I_{\q_1}$ with $\psi_1(\eta_1)=-1$. 
If $k\geq1$ and $\psi_k$, $\q_k$, and $\eta_k$ have been constructed,
choose auxiliary data $(\Sigma_k,M_k)$ for $A_k$.
Since $\q_k$ was chosen as part of an admissible triple for $A_{k-1}$,
it is unramified in $L/K$. Since $\eta_k \in I_{\q_k}$, it fixes $L$, and we may apply
Proposition~\ref{twist} to $A_k$ with
$\tau=\eta_k|_{M_k}\in\Gal(M_k/L)$ and $\omega=1$.
We may choose $\q_{k+1}$ distinct from $\q_1,\ldots,\q_k$, since Proposition~\ref{twist} gives infinitely many choices. Take the corresponding
$\psi_{k+1}$ and choose
$\eta_{k+1}\in I_{\q_{k+1}}$ with $\psi_{k+1}(\eta_{k+1})=-1$.

For $k\geq1$, put
$$
U_k:=\delta_2^{\chi_k}(A(K)[2])\subseteq\hat S_k,
\qquad
U_k':=\delta_2^{\chi_k}(B(K)[2])\subseteq\hat T_k,
$$
where $\delta_2^{\chi_k}$ denotes the Kummer map of $A_k$ or $B_k$.
We view Selmer groups for different twists inside the common cohomology
groups $H^1(K,A[2])$ and $H^1(K,B[2])$, respectively.
Proposition~\ref{twist}, applied to $A_{k-1}$ and $\psi_k$ with
$X=A[2]$, gives the following.
\begin{itemize}
\item[(a)] $\hat S_{k-1}\oplus U_k\subseteq\hat S_k$,
$\dim_{\F_2}U_k=m(A)$, and $r_2(A_k)\leq r_2(A_{k-1})+2g$. The same
holds for $B$. If $A(K)[2]=A[2]$, then $\hat S_k=\hat S_{k-1}\oplus U_k$
and $\hat T_k=\hat T_{k-1}\oplus U'_k$.
\item[(b)] $a(\eta_k)=0$ for $a\in\hat S_{k-1}$ and for
$a\in\hat T_{k-1}$. Moreover, $\delta_2^{\chi_k}(P)(\eta_k)=P$ for
$P\in A(K)[2]$ and for $P\in B(K)[2]$.
\item[(c)] For $a\in\hat S_{k-1}$ and $b\in\hat T_{k-1}$, we have
$\langle a,b\rangle_{\chi_1}=\langle a,b\rangle_A$ if $k=1$, and
$$
\langle a,b\rangle_{\chi_k}
=\langle a,b\rangle_{\chi_{k-1}}
+\langle a(\eta_{k-1}),b(\eta_{k-1})\rangle_{\weil}
\quad\text{if }k\geq2.
$$
\end{itemize}
By (a), the character $\chi_{n+1}$ satisfies the asserted bounds for
$r_2$, with equality if $A(K)[2]=A[2]$.

For $k\geq1$, let $R_k$ be the rank of the restriction of
$\langle\ ,\ \rangle_{\chi_k}$ to $\hat S_{k-1}\times\hat T_{k-1}$. By (c),
$R_1=c_2(A)$. Let $k\geq1$. The elements of $U_k$ and $U_k'$ are Kummer
images of rational points of $A_k$ and $B_k$, so they lie in the left
and right kernels of $\langle\ ,\ \rangle_{\chi_k}$, respectively. By (b)
and by (c) with $k+1$ in place of $k$, we have, for $a\in\hat S_{k-1}$,
$b\in\hat T_{k-1}$, $P\in A(K)[2]$ and $Q\in B(K)[2]$,
\begin{align*}
\langle a,b\rangle_{\chi_{k+1}}&=\langle a,b\rangle_{\chi_k},&
\langle a,\delta_2^{\chi_k}(Q)\rangle_{\chi_{k+1}}&=0,\\
\langle\delta_2^{\chi_k}(P),b\rangle_{\chi_{k+1}}&=0,&
\langle\delta_2^{\chi_k}(P),\delta_2^{\chi_k}(Q)\rangle_{\chi_{k+1}}
&=\langle P,Q\rangle_{\weil}.
\end{align*}
The injectivity of $\delta_2^{\chi_k}$ identifies $A(K)[2]$ with $U_k$
and $B(K)[2]$ with $U_k'$. Under these identifications, the preceding
equalities give
\[
\bigl\langle a+\delta_2^{\chi_k}(P),\,
             b+\delta_2^{\chi_k}(Q)\bigr\rangle_{\chi_{k+1}}
=
\langle a,b\rangle_{\chi_k}+\langle P,Q\rangle_{\weil}
\]
for all $a\in\hat S_{k-1}$, $b\in\hat T_{k-1}$,
$P\in A(K)[2]$, and $Q\in B(K)[2]$.

By Definition~\ref{defrho}, the restriction of
$\langle\, ,\,\rangle_{\chi_{k+1}}$ to
$(\hat S_{k-1}\oplus U_k)\times(\hat T_{k-1}\oplus U_k')$
therefore has rank $R_k+\rho(A)$. By (a), this product is contained in
$\hat S_k\times\hat T_k$, on which the same pairing has rank $R_{k+1}$.
Hence
\[
R_{k+1}\geq R_k+\rho(A).
\] 
We obtain
$$
c_2(A_{n+1})\geq R_{n+1}\geq c_2(A)+\rho(A)\,n.
$$

Suppose now that $A(K)[2]=A[2]$. Then $\rho(A)=2g$, and by (a),
$\hat S_k=\hat S_{k-1}\oplus U_k$ and $\hat T_k=\hat T_{k-1}\oplus U_k'$
for every $k\geq1$. A computation similar to the one above shows, by induction on $k$,
that the restriction of $\langle\ ,\ \rangle_{\chi_k}$ to
$\hat S_k\times\hat T_k$ is the orthogonal sum of $\langle\ ,\ \rangle_A$
on $S\times T$, of $k-1$ copies of the perfect Weil pairing
$A[2]\times B[2]\to\Z/2\Z$, and of the zero pairing on
$U_k\times U_k'$. Hence $c_2(A_k)=c_2(A)+2g(k-1)$, and in particular
$c_2(A_{n+1})=c_2(A)+2gn$. More explicitly, the left and right
kernels are the images of the respective $4$-Selmer groups, so this
decomposition gives
$$
[2]\Sel_4(A_k/K)=[2]\Sel_4(A/K)\oplus U_k,\qquad
[2]\Sel_4(B_k/K)=[2]\Sel_4(B/K)\oplus U'_k
$$
inside the same cohomology groups.

There are infinitely many choices of $\q_{n+1}$ in the last step, and
distinct choices give distinct characters $\chi_{n+1}$.
\end{proof}

\begin{example}\label{exhyp2}
Let $g\geq2$, and let $C/K$ be the hyperelliptic curve
$$
y^2=(x-\alpha_1)(x-\alpha_2)h(x),
$$
where $\alpha_1\neq\alpha_2$ lie in $K$ and $h\in K[x]$ is irreducible
of degree $2g-1$. Let $J$ be the Jacobian of $C$ with its canonical
principal polarization, and let $P_i\in J(K)[2]$ be the class of
$(\alpha_i,0)-\infty$. Since $G_K$ acts transitively on the roots of $h$, the description of
$J[2]$ in terms of the branch points \cite[Ch.~IIIa, \S2]{mumfordtheta2}
gives $J(K)[2]=\langle P_1,P_2\rangle$.
The sets $\{(\alpha_1,0),\infty\}$ and $\{(\alpha_2,0),\infty\}$
representing $P_1$ and $P_2$, respectively, intersect only at $\infty$.
Hence $\langle P_1,P_2\rangle_{\weil}=1$ in $\F_2$
by \cite[Ch.~IIIa, \S6, Proposition~6.3(a)]{mumfordtheta2}.
Hence $m(J)=\rho(J)=2<2g$. In particular, $J(K)[2]\neq J[2]$, and
Theorem~\ref{thm:general} gives infinitely many quadratic twists with
$\dim_{\F_2}\Sha(J^\chi/K)[2]\geq2n$. If, moreover, $\Gal(h)$ contains a $(2g-1)$-cycle, then
Theorem~\ref{thm:ppav} gives the exact increments in $r_2$ and $c_2$
stated in Proposition~\ref{hyperelliptic}(b).
For these twists, since $m(J)=2$ and
$c_2(J^\chi)\leq\dim_{\F_2}\Sha(J^\chi/K)[2]$, \eqref{eqrank} gives
$$
\rank \, J^\chi(K)\leq r_2(J^\chi)-2-c_2(J^\chi)
=r_2(J)-c_2(J).
$$
\end{example}

\begin{rem}\label{obstruction}
If $\rho(A)=0$ (e.g., when $A$ is principally polarized over $K$
and $m(A)=1$), then the lower bound in Theorem~\ref{thm:general}
reduces to $c_2(A^\chi)\geq c_2(A)$.
The proof computes the contribution of the
Kummer images of the rational $2$-torsion points, which lie in the
kernels of the pairing before the next twist. By
Proposition~\ref{twist}(iii), evaluation at $\eta$ identifies the
quotient $\Sel_2(A^\chi/K)/S$ with a subspace of $X$, and likewise for
$B$. The classes outside the Kummer images of rational $2$-torsion
points need not lie in the kernels. After the next twist, their
pairing is the sum of the previous pairing and the Weil pairing of their
values at $\eta$. In general, the construction with $\omega=1$
determines neither the rank of this sum nor the dimension of the
quotient. Under the hypotheses of Section~\ref{sec5},
we can choose $\omega$ so that $X$ is two-dimensional. The quotient
contains the class of a nonzero rational $2$-torsion point under the
Kummer map, and the parity theorem then forces its dimension to be $2$.
\end{rem}

\section{Principally polarized abelian varieties}\label{sec5}

In this section, we prove Theorem~\ref{thm:ppav}. We keep the notation
of Sections~\ref{sec2} and~\ref{sec3}.

\begin{defn}\label{condU}
We say that $A$ satisfies \emph{condition~$(\mathrm{U})$} if there is an
element $\bar\omega\in\Gal(L/K)$ of odd order such that
$\dim_{\F_2}A[2]^{\bar\omega}=2$.
\end{defn}

Since $A(K)[2]\subseteq A[2]^{\bar\omega}$, condition~$(\mathrm{U})$
implies $m(A)\leq2$. 
Since $A^\chi[2]\simeq A[2]$ as $G_K$-modules for every quadratic
character $\chi$, condition~$(\mathrm{U})$ holds for $A^\chi$
if and only if it holds for $A$.
Every elliptic curve satisfies condition~$(\mathrm{U})$, with
$\bar\omega=1$. If $g\geq2$, then $\bar\omega\neq1$. In particular,
condition~$(\mathrm{U})$ fails if $g\geq2$ and $\Gal(L/K)$ is a
$2$-group.

\begin{prop}\label{Uprime}
Retain the hypotheses and notation of Proposition~\ref{twist}.
Suppose further that $A$ is principally polarized over $K$,
that $A(K)[2]\neq0$, and that $\dim_{\F_2}X=2$.
Then
$$
\Sel_2(A^\chi/K)=\Sel_2(A/K)^\q,
\qquad
r_2(A^\chi)=r_2(A)+2,
$$
and evaluation at $\eta$ induces an isomorphism
$\Sel_2(A^\chi/K)/S\simeq X$. The same holds for $B$, $T$ and $X'$.
\end{prop}

\begin{proof}
By Proposition~\ref{twist}(ii) and (iii),
$$
r_2(A)+1\leq r_2(A^\chi)\leq\dim_{\F_2}\Sel_2(A/K)^\q=r_2(A)+2.
$$
By Corollary~\ref{cor:parity_specialcase} and
Proposition~\ref{twist}(i), the difference $r_2(A^\chi)-r_2(A)$ is even
since 
$$\dim_{\F_2}A(K_\q)[2]=\dim_{\F_2}X=2.$$
The preceding bounds therefore give $r_2(A^\chi)=r_2(A)+2$ and
$\Sel_2(A^\chi/K)=\Sel_2(A/K)^\q$. 

The injective map $\Sel_2(A^\chi/K)/S\to X$ of Proposition~\ref{twist}(iii)
is then an isomorphism, since both spaces have dimension $2$. The
polarization identifies $B$ with $A$, so $B$ is principally polarized
with $B(K)[2]\neq0$. Since $\dim_{\F_2}X'=\dim_{\F_2}X$ by
Lemma~\ref{oddorder}, the same argument applies to $B$.
\end{proof}

\begin{thm}[=Theorem~\ref{thm:ppav}]\label{thm:ppav-body}
Let $A$ be a principally polarized abelian variety over a number field
$K$. Suppose that $A(K)[2]\neq0$ and that $A$ satisfies
condition~$(\mathrm{U})$. Then, for every integer $n\geq1$, there are
infinitely many quadratic characters $\chi$ such that
$$
r_2(A^\chi)=r_2(A)+2n+2,
\qquad
c_2(A)+2n\leq c_2(A^\chi)\leq c_2(A)+2n+2.
$$
If $m(A)=2$, then these characters satisfy $c_2(A^\chi)=c_2(A)+2n$.
\end{thm}

\begin{proof}
Let $\lambda\colon A\to B$ be the principal polarization. For every
quadratic character $\psi$, it induces a principal polarization of
$A^\psi$ defined over $K$ \cite[Lemma~4.16]{morgan}. Moreover,
$A^\psi(K)[2]=A(K)[2]$. Thus every quadratic twist of $A$ satisfies the
hypotheses of the theorem.

Choose $\bar\omega$ as in Definition~\ref{condU}, and put
$X:=A[2]^{\bar\omega}$ and $X':=B[2]^{\bar\omega}=\lambda(X)$. By
Lemma~\ref{oddorder}, the Weil pairing restricts to a perfect pairing
$X\times X'\to\Z/2\Z$. Fix a nonzero $P\in A(K)[2]$ and put
$P':=\lambda(P)\in B(K)[2]$. Then $P\in X$, $P'\in X'$, and
$\langle P,P'\rangle_{\weil}=0$ because the form
$(x,y)\mapsto\langle x,\lambda(y)\rangle_{\weil}$ is alternating.

We construct quadratic characters $\psi_1,\psi_2,\ldots$, primes
$\q_1,\q_2,\ldots$ and elements $\eta_1,\eta_2,\ldots$ inductively, and
we use the notation $\chi_k$, $A_k$, $B_k$, $\hat S_k$ and $\hat T_k$
from the proof of Theorem~\ref{thm:general-body}. Choose auxiliary data
$(\Sigma_0,M_0)$ for $A$. Let $\tilde\omega\in\Gal(M_0/K)$ be a lift of
$\bar\omega$, write its order as $2^jk$ with $k$ odd, and choose $t$
with $2^jt\equiv1\pmod k$. Then $\omega_0:=\tilde\omega^{2^jt}$ has odd
order and maps to $\bar\omega$, since the order of $\bar\omega$ divides
$k$. Apply Proposition~\ref{twist} to $A$ with $\tau=1$ and
$\omega=\omega_0$. This gives $\psi_1$ and $\q_1$. Choose
$\eta_1\in I_{\q_1}$ with $\psi_1(\eta_1)=-1$.

Suppose that $k\geq1$ and that $\psi_k$, $\q_k$ and $\eta_k$ have been
constructed. Choose auxiliary data $(\Sigma_k,M_k)$ for $A_k$. By
Lemma~\ref{nextpair}, applied to the step that produced $\psi_k$, there
is an element $\omega_k\in\Gal(M_k/K)$ of odd order that commutes with
$\eta_k^2$ and has the same image in $\Gal(L/K)$ as $\omega_{k-1}$. By
induction, this image is $\bar\omega$. Apply Proposition~\ref{twist} to
$A_k$ with $\tau=\eta_k$ and $\omega=\omega_k$. Among the infinitely
many primes given by the proposition, choose $\q_{k+1}$ distinct from
$\q_1,\ldots,\q_k$ and take the corresponding character $\psi_{k+1}$.
Choose $\eta_{k+1}\in I_{\q_{k+1}}$ with
$\psi_{k+1}(\eta_{k+1})=-1$.

At each step, the space $X$ of Proposition~\ref{twist} is
$A[2]^{\bar\omega}$, which has dimension $2$. Hence
Propositions~\ref{twist} and~\ref{Uprime}, applied to $A_k$ and
$\psi_{k+1}$ for $k\geq0$, give the following.
\begin{itemize}
\item[(a)] $r_2(A_{k+1})=r_2(A_k)+2$.
\item[(b)] Evaluation at $\eta_{k+1}$ vanishes on $\hat S_k$ and
$\hat T_k$, and it induces isomorphisms $\hat S_{k+1}/\hat S_k\simeq X$
and $\hat T_{k+1}/\hat T_k\simeq X'$. For every $D\in A(K)[2]$ or
$D\in B(K)[2]$, we have $\delta_2^{\chi_{k+1}}(D)(\eta_{k+1})=D$.
\item[(c)] For $a\in\hat S_k$ and $b\in\hat T_k$, we have
$\langle a,b\rangle_{\chi_1}=\langle a,b\rangle_A$ if $k=0$, and
$$
\langle a,b\rangle_{\chi_{k+1}}
=\langle a,b\rangle_{\chi_k}
+\langle a(\eta_k),b(\eta_k)\rangle_{\weil}
\quad\text{if }k\geq1.
$$
\end{itemize}
By (a), $r_2(A_{n+1})=r_2(A)+2n+2$.

We claim that, for $0\leq k\leq n$, there are decompositions
$$
\hat S_k=N_k\oplus R_k,
\qquad
\hat T_k=N_k'\oplus Q_k
$$
with $\dim_{\F_2}N_k=\dim_{\F_2}N_k'=c_2(A)+2k$ such that
$\langle\ ,\ \rangle_{\chi_{k+1}}$ restricts to a perfect pairing
$N_k\times N_k'\to\Z/2\Z$ and
$$
\langle R_k,\hat T_k\rangle_{\chi_{k+1}}=0,
\qquad
\langle\hat S_k,Q_k\rangle_{\chi_{k+1}}=0.
$$
In particular, the restriction of $\langle\ ,\ \rangle_{\chi_{k+1}}$ to
$\hat S_k\times\hat T_k$ has rank $c_2(A)+2k$.

For $k=0$, let $R_0\subseteq S$ and $Q_0\subseteq T$ be the left and right
kernels of $\langle\ ,\ \rangle_A$, and choose complements $N_0$ and
$N_0'$. Then $\langle\ ,\ \rangle_A$ is perfect on $N_0\times N_0'$, and
both spaces have dimension $c_2(A)$. By (c),
$\langle\ ,\ \rangle_{\chi_1}$ agrees with $\langle\ ,\ \rangle_A$ on
$S\times T$.

Suppose that the claim holds for some $k<n$, and write $\eta=\eta_{k+1}$.
Put
$$
u:=\delta_2^{\chi_{k+1}}(P)\in\hat S_{k+1},
\qquad
v:=\delta_2^{\chi_{k+1}}(P')\in\hat T_{k+1}.
$$
By (b), we may choose $u'\in\hat S_{k+1}$ and $v_0\in\hat T_{k+1}$ such
that $P,u'(\eta)$ form a basis of $X$ and $P',v_0(\eta)$ form a basis of
$X'$. Since $\langle\ ,\ \rangle_{\chi_{k+1}}$ is perfect on
$N_k\times N_k'$, there is $y\in N_k'$ such that
$\langle x,y\rangle_{\chi_{k+1}}=\langle x,v_0\rangle_{\chi_{k+1}}$ for
all $x\in N_k$. Put $v':=v_0+y$. Then
$\langle N_k,v'\rangle_{\chi_{k+1}}=0$, and $v'(\eta)=v_0(\eta)$ by (b).
With respect to the bases $P,u'(\eta)$ of $X$ and $P',v'(\eta)$ of $X'$,
the Weil pairing has a matrix of the form
$\left(\begin{smallmatrix}0&\alpha\\ \beta&\gamma\end{smallmatrix}\right)$.
This matrix is invertible, so $\alpha=\beta=1$. That is,
\begin{equation}\label{weilone}
\langle P,v'(\eta)\rangle_{\weil}
=\langle u'(\eta),P'\rangle_{\weil}=1.
\end{equation}
For $a\in R_k$ and $b\in Q_k$, put
$$
a^*:=a+\langle a,v'\rangle_{\chi_{k+1}}\,u,
\qquad
b^*:=b+\langle u',b\rangle_{\chi_{k+1}}\,v,
$$
and define
$$
N_{k+1}:=N_k\oplus\F_2u\oplus\F_2u',
\qquad
R_{k+1}:=\{a^*:a\in R_k\},
$$
$$
N_{k+1}':=N_k'\oplus\F_2v\oplus\F_2v',
\qquad
Q_{k+1}:=\{b^*:b\in Q_k\}.
$$
By (b), $\hat S_{k+1}=\hat S_k\oplus\F_2u\oplus\F_2u'$.
The projection from $\hat S_{k+1}$ onto $\hat S_k$ associated with
this decomposition sends $a^*$ to $a$ for every $a\in R_k$.
Thus $R_{k+1}$ maps isomorphically onto $R_k$, while $N_{k+1}$ is
the inverse image of $N_k$. Since $\hat S_k=N_k\oplus R_k$, it follows
that $\hat S_{k+1}=N_{k+1}\oplus R_{k+1}$.
Similarly,
$\hat T_{k+1}=N_{k+1}'\oplus Q_{k+1}$. Both $N_{k+1}$ and $N'_{k+1}$
have dimension $c_2(A)+2k+2$.

We compute $\langle\ ,\ \rangle_{\chi_{k+2}}$ on
$\hat S_{k+1}\times\hat T_{k+1}$ using (c) with $k+1$ in place of $k$.
The classes $u$ and $v$ are Kummer images of rational points of
$A_{k+1}$ and $B_{k+1}$, so they lie in the left and right kernels of
$\langle\ ,\ \rangle_{\chi_{k+1}}$, respectively. Moreover, by (b), every class in $\hat S_k$ or $\hat T_k$ vanishes at $\eta$. If the rows
correspond to $N_k$, $u$, $u'$ and the columns to $N_k'$, $v$, $v'$, the
Gram matrix of $\langle\ ,\ \rangle_{\chi_{k+2}}$ on
$N_{k+1}\times N_{k+1}'$ is
$$
\begin{pmatrix}
G&0&0\\
0&0&1\\
*&1&*
\end{pmatrix},
$$
where $G$ is the Gram matrix of $\langle\ ,\ \rangle_{\chi_{k+1}}$ on
$N_k\times N_k'$. Indeed, by (b), (c), and \eqref{weilone},
$\langle u,v\rangle_{\chi_{k+2}}=\langle P,P'\rangle_{\weil}=0$,
$\langle u,v'\rangle_{\chi_{k+2}}
=\langle P,v'(\eta)\rangle_{\weil}=1$, and
$\langle u',v\rangle_{\chi_{k+2}}
=\langle u'(\eta),P'\rangle_{\weil}=1$. Since $G$ is invertible, so is
this matrix. In other words, $\langle\, ,\,\rangle_{\chi_{k+2}}$ restricts
to a perfect pairing on $N_{k+1}\times N_{k+1}'$.

Let $a\in R_k$, and put $\epsilon=\langle a,v'\rangle_{\chi_{k+1}}$, so
that $a^*(\eta)=\epsilon P$. For $y\in\hat T_k$, we have
$\langle a^*,y\rangle_{\chi_{k+2}}
=\langle a,y\rangle_{\chi_{k+1}}+\epsilon\langle u,y\rangle_{\chi_{k+1}}
=0$. Moreover,
$\langle a^*,v\rangle_{\chi_{k+2}}
=\epsilon\langle P,P'\rangle_{\weil}=0$, and, by \eqref{weilone},
$$
\langle a^*,v'\rangle_{\chi_{k+2}}
=\langle a,v'\rangle_{\chi_{k+1}}
+\epsilon\langle u,v'\rangle_{\chi_{k+1}}
+\epsilon\langle P,v'(\eta)\rangle_{\weil}
=\epsilon+0+\epsilon=0.
$$
Hence $\langle R_{k+1},\hat T_{k+1}\rangle_{\chi_{k+2}}=0$. Similarly, let
$b\in Q_k$ and put $\epsilon'=\langle u',b\rangle_{\chi_{k+1}}$, so that
$b^*(\eta)=\epsilon'P'$. For $x\in\hat S_k$, we have
$\langle x,b^*\rangle_{\chi_{k+2}}
=\langle x,b\rangle_{\chi_{k+1}}+\epsilon'\langle x,v\rangle_{\chi_{k+1}}
=0$. Moreover,
$\langle u,b^*\rangle_{\chi_{k+2}}
=\epsilon'\langle P,P'\rangle_{\weil}=0$, and
$$
\langle u',b^*\rangle_{\chi_{k+2}}
=\langle u',b\rangle_{\chi_{k+1}}
+\epsilon'\langle u',v\rangle_{\chi_{k+1}}
+\epsilon'\langle u'(\eta),P'\rangle_{\weil}
=\epsilon'+0+\epsilon'=0.
$$
Hence $\langle\hat S_{k+1},Q_{k+1}\rangle_{\chi_{k+2}}=0$. Therefore, the claim follows by induction.

Put $\chi=\chi_{n+1}$. By (b), we may write
$$
\hat S_{n+1}=\hat S_n\oplus\F_2w\oplus\F_2z,
\qquad
\hat T_{n+1}=\hat T_n\oplus\F_2w'\oplus\F_2z'.
$$
Here $w=\delta_2^\chi(P)$ and $w'=\delta_2^\chi(P')$.
Choose $z$ and $z'$ so that $P,z(\eta_{n+1})$ form a basis of $X$
and $P',z'(\eta_{n+1})$ form a basis of $X'$.
The two
classes $w$ and $w'$ lie in the left and right kernels of $\langle\ ,\ \rangle_\chi$,
respectively. By the claim for $k=n$, the restriction of
$\langle\ ,\ \rangle_\chi$ to $\hat S_n\times\hat T_n$ has rank
$c_2(A)+2n$. Adjoining the row of $z$ and the column of $z'$ increases
the rank by at most $2$, and adjoining $w$ and $w'$ does not change it.
Hence
$$
r_2(A^\chi)=r_2(A)+2n+2,
\qquad
c_2(A)+2n\leq c_2(A^\chi)\leq c_2(A)+2n+2.
$$
If $m(A)=2$, then $A(K)[2]=X$ and $B(K)[2]=\lambda(X)=X'$.
Choose $D\in A(K)[2]$ so that $P,D$ form a basis of $X$. By (b), we
may take $z=\delta_2^\chi(D)$ and $z'=\delta_2^\chi(\lambda(D))$.
These classes also come from rational points, so their row and column
vanish. It follows that $c_2(A^\chi)=c_2(A)+2n$.

There are infinitely many choices of $\q_{n+1}$ in the last step, and
distinct choices give distinct characters.
\end{proof}

\begin{rem}\label{rem:firsttwist}
We explain the role of the first twist in the proofs of
Theorems~\ref{thm:general-body} and~\ref{thm:ppav-body}.
Suppose, for simplicity, that $A(K)[2]=A[2]$.
One might hope to remove the first twist from the construction
by choosing $\tau\in G_K$ such that
$$
\langle\delta_2(P)(\tau),\delta_2(Q)(\tau)\rangle_{\weil}
=\langle P,Q\rangle_{\weil}
$$
for all $P\in A[2]$ and $Q\in B[2]$.
Indeed, by Proposition~\ref{twist}(iv) and (v), such a choice of $\tau$
would turn the zero pairing on
$\delta_2(A[2])\times\delta_2(B[2])$ into a perfect pairing
after a single twist, increasing the rank of the pairing
by $2g$ already at the first step.
For elliptic curves $E/K$ with $E(K)[2]=E[2]$ and
$[K(E[4]):K]>4$, we show in Lemma~\ref{galelement} that
such a $\tau$ exists and use it to omit the first twist
in the proof of Proposition~\ref{ellipticcase}.

In general, however, such an element need not exist.
For instance, if $A(K)[4]=A[4]$, then every $P\in A[2]$
is divisible by $2$ in $A(K)$, so $\delta_2(P)=0$.

The first twist with $\tau=1$ preserves the pairing on $S\times T$
and provides an element $\eta_1\in I_{\q_1}$ satisfying
$$
\delta_2^{\chi_1}(P)(\eta_1)=P,\qquad
\delta_2^{\chi_1}(Q)(\eta_1)=Q
$$
for all $P\in A[2]$ and $Q\in B[2]$.
Moreover, evaluation at $\eta_1$ vanishes on both $S$ and $T$.
Thus, taking $\tau=\eta_1$ in the second step allows us to
increase the rank of the pairing by $2g$ while preserving
its restriction to $S\times T$.
\end{rem}

We now describe condition~$(\mathrm{U})$ for Jacobians of odd degree
hyperelliptic curves.

\begin{prop}\label{hyperelliptic}
Let $f\in K[x]$ be a separable polynomial of odd degree $2g+1\geq5$, let
$J$ be the Jacobian of $y^2=f(x)$ with its canonical principal
polarization, and let $\cR$ be the set of roots of $f$ in $\bar K$. Then
$L=K(J[2])$ is the splitting field of $f$, and the following hold.
\begin{enumerate}
\item The number of irreducible factors of $f$
over $K$ is $m(J)+1$.
\item For every $\bar\omega\in\Gal(L/K)$, the number of orbits of
$\bar\omega$ on $\cR$ is $\dim_{\F_2}J[2]^{\bar\omega}+1$.
\end{enumerate}
Consequently, $J$ satisfies the hypotheses of Theorem~\ref{thm:ppav} if
and only if $f$ is reducible over $K$ and $\Gal(L/K)$ contains an
element of odd order with exactly three orbits on $\cR$. In particular,
this holds in each of the following cases.
\begin{itemize}
\item[(a)] $f=x\,h(x)$, where $h(0)\neq0$ and $\Gal(h)$ contains the
alternating group $A_{2g}$. In this case, $m(J)=1$ and $\rho(J)=0$. For every integer $n\geq1$, there are
infinitely many quadratic characters $\chi$ such that
$$
r_2(J^\chi)=r_2(J)+2n+2,
\qquad
c_2(J)+2n\leq c_2(J^\chi)\leq c_2(J)+2n+2.
$$
\item[(b)] $f=(x-\alpha_1)(x-\alpha_2)h(x)$, where $\alpha_1,\alpha_2\in K$
and $\Gal(h)$ contains a $(2g-1)$-cycle. In this case,
$m(J)=\rho(J)=2$. For every $n\geq1$, there are therefore infinitely
many quadratic characters $\chi$ such that
$$
r_2(J^\chi)=r_2(J)+2n+2,\qquad c_2(J^\chi)=c_2(J)+2n.
$$
\end{itemize}
\end{prop}

\begin{proof}
By \cite[Remark~1.2]{yuhyperelliptic}, we have
$J[2]\simeq\F_2^{\cR}/\F_2\mathbf{1}$ as $G_K$-modules,
where $\mathbf{1}=(1,\ldots,1)$.
Since $|\cR|$ is odd, the coordinate sum of $\mathbf{1}$ is $1$ in $\F_2$.
Thus the kernel of the coordinate sum map is a $G_K$-stable complement
to $\F_2\mathbf{1}$ and maps isomorphically onto $J[2]$.
Hence $\F_2^{\cR}\simeq\F_2\oplus J[2]$ as $G_K$-modules.
Thus the actions on $\cR$ and on $J[2]$ have the same kernel, so
$K(J[2])$ is the splitting field of $f$. Taking $G_K$-invariants
gives (i), since the $G_K$-orbits on $\cR$ correspond to the
irreducible factors of $f$. Part (ii) is
\cite[Lemma~2.12]{yuhyperelliptic} with $p=2$. The stated equivalence
now follows from (i) and (ii).

In both (a) and (b), $\Gal(h)$ is transitive on the roots of $h$
and contains a $(2g-1)$-cycle. Thus $h$ is irreducible, and the $(2g-1)$-cycle has odd order and exactly three orbits on $\cR$, since it fixes the
other two roots of $f$. By (i), $m(J)=1$ in (a) and $m(J)=2$ in (b).
In (a), the Weil pairing on the one-dimensional space $J(K)[2]$
is alternating, so $\rho(J)=0$. In (b), the Weil pairing computation in Example~\ref{exhyp2} gives $\rho(J)=2$. 
Finally, the asserted equalities and
inequalities for $r_2$ and $c_2$ in both cases follow from
Theorem~\ref{thm:ppav}.
\end{proof}

\begin{rem}
By Hilbert's irreducibility theorem, a monic polynomial $h$ of degree
$2g$ has $\Gal(h)\simeq S_{2g}$ outside a thin subset of its
coefficient space. Thus case~(a) of Proposition~\ref{hyperelliptic}
applies to the generic family $y^2=xh(x)$ with a rational
Weierstrass point at $x=0$.

Since $\rho(J)=0$ in this family, the lower bound in
Theorem~\ref{thm:general} reduces to $c_2(J^\chi)\geq c_2(J)$.
For each $n\geq1$, Theorem~\ref{thm:ppav} gives infinitely many
quadratic twists satisfying the stronger bound
$c_2(J^\chi)\geq c_2(J)+2n$, with $r_2(J^\chi)=r_2(J)+2n+2$.
Since $m(J^\chi)=1$, it follows from \eqref{eqrank} that
$$
\dim_{\F_2}\Sha(J^\chi/K)[2]\geq c_2(J)+2n,
\qquad
\rank \, J^\chi(K)\leq r_2(J)-c_2(J)+1.
$$
\end{rem}

\section{Elliptic curves}\label{sec6}

In this section, let $E$ denote an elliptic curve over a number field $K$. We
identify $E$ with its dual via the canonical principal polarization.
Put $L=K(E[2])$. Then $T=S=\Sel_2(E/K)$, and $\langle\ ,\ \rangle_E$ is a pairing on
$S\times S$. Since the Cassels--Tate pairing on $\Sha(E/K)$ is alternating
by \cite[\S3(viii)]{Cassels4}, so is $\langle\ ,\ \rangle_E$, and the same
holds for every quadratic twist of $E$.

\subsection{Proof of Theorem~\ref{thm:main-elliptic} when $E(K)[2]\neq0$}
Every elliptic curve is principally polarized and satisfies
condition~$(\mathrm{U})$ with $\bar\omega=1$. Hence, if $E(K)[2]\neq0$,
Theorem~\ref{thm:ppav-body} gives infinitely many quadratic characters
$\chi$ with
$$
r_2(E^\chi)=r_2(E)+2n+2,
\qquad
c_2(E)+2n\leq c_2(E^\chi)\leq c_2(E)+2n+2.
$$

\subsection{Elliptic curves without rational $2$-torsion}
Suppose that $E(K)[2]=0$. Then the group $\Gal(L/K)$ is isomorphic to
$\Z/3\Z$ or to $S_3$. In this case, there are no rational $2$-torsion points whose Kummer images
force the Selmer rank to increase. Instead, we prescribe the local
character at the twisting prime and realize it globally using an
auxiliary prime.

\begin{defn}
Let $(\Sigma,M)$ be auxiliary data for $E$. For $0 \le i \le 2$, put
$$
\P_i:=\{\q\notin\Sigma : \dim_{\F_2} E[2]^{G_{K_\q}}=i\}.
$$
\end{defn}

\begin{lem}\label{froblem}
Let $\q\notin\Sigma$, and let $\Frob_\q|_L\in \Gal(L/K)$ be a Frobenius
element at a prime above $\q$. Then
\begin{enumerate}
  \item $\q\in\P_2$ if and only if $\Frob_\q|_L=1,$
  \item $\q\in\P_1$ if and only if $\Frob_\q|_L$ has order exactly 2,
  \item $\q\in\P_0$ if and only if $(\Frob_\q|_L)^2\ne 1.$
\end{enumerate}
\end{lem}
\begin{proof}
See \cite[Lemma 4.3]{kmr1}.
\end{proof}

\begin{prop}\label{prop5}
Suppose that $E(K)[2]=0$, and let $\tau\in\Gal(M/L)$. Then there are
infinitely many quadratic characters $\chi \in \Hom(G_K, \mu_2)$ with the following
properties. There is an admissible triple $(\tau,1,\q)$ such that
$\chi_\q$ is ramified, and, for every $\eta\in I_\q$ with
$\chi(\eta)=-1$,
\begin{enumerate}
\item $S\subseteq\Sel_2(E^\chi/K)$ and $r_2(E^\chi)=r_2(E)+2$;
\item evaluation at $\eta$ induces an isomorphism
$\Sel_2(E^\chi/K)/S\simeq E[2]$;
\item $\langle a,b\rangle_\chi=\langle a,b\rangle_E
+\langle a(\tau),b(\tau)\rangle_{\weil}$ for all $a,b\in S$.
\end{enumerate}
\end{prop}

\begin{proof}
Choose one of the infinitely many admissible triples $(\tau,1,\q)$.
Since $\tau^2$ acts trivially on $L$, Lemma~\ref{froblem} gives
$\q\in\P_2$, so $E(K_\q)[2]=E[2]$. By Lemma~\ref{frobprime},
$\loc_\q(S)=0$. 
Since $\q\in\P_2$ and $\loc_\q(S)=0$, the argument in
\cite[proof of Proposition~6.6]{yuhyperelliptic}
shows that there exists a ramified character
$\psi'_\q\in\Hom(G_{K_\q},\mu_2)$ such that
$$
\dim_{\F_2}\Sel_2(E/K,\psi'_\q)=r_2(E)+2.
$$
Since $\loc_\q(S)=0$, we have $S=\Sel_2(E/K)_\q$.
Theorem~\ref{dual} and Lemma~\ref{local}(iii) therefore give
$\dim_{\F_2}\Sel_2(E/K)^\q=r_2(E)+\dim_{\F_2}E(K_\q)[2]=r_2(E)+2$.
The inclusion $\Sel_2(E/K,\psi'_\q)\subseteq\Sel_2(E/K)^\q$ is thus an
equality.

Since $\mathrm{Pic}(\O_{K,\Sigma})=0$, we may choose $u=u_\q$ such that
$\q \O_{K,\Sigma}=(u)$ in $\O_{K,\Sigma}$. The extension $K(\sqrt{u})$ is
ramified at $\q$, whereas $M$ is unramified there, so $K(\sqrt u)$ and
$M$ are linearly disjoint over $K$. Since $\Gal(L/K)$ contains an
element of order $3$, there is an element $\sigma'\in \Gal(M/K)$ of odd
order whose image in $\Gal(L/K)$ has order $3$. By the Chebotarev
density theorem, there is a prime $\p\notin\Sigma\cup\{\q\}$, unramified
in $MK(\sqrt{u})$, with $\Frob_\p(\sqrt{u})=-\sqrt{u}$ and a
decomposition group whose Frobenius elements map to $\sigma'$ in
$\Gal(M/K)$. Then $(1,\sigma',\p)$ is an admissible triple, and
Lemma~\ref{froblem} gives $\p\in\P_0$.
Since $\p\nmid2$, local Tate duality yields
$\dim_{\F_2}H^1(K_\p,E[2])
=2\dim_{\F_2}E(K_\p)[2]=0.$
Therefore, $H^1(K_\p,E[2])=0$. By Lemma~\ref{frobprime}(i), we have
$\O_{K,\Sigma}^\times \subseteq (K_\p^\times)^2$ and
$\O_{K,\Sigma}^\times \subseteq (K_\q^\times)^2$. Choose the nontrivial
character $\phi_\p\in\Hom(\O_\p^\times,\mu_2)$. Since $u$ is a unit at
$\p$ that is not a square in $K_\p$, we have $\phi_\p(u)=-1$. Writing
$\psi_\q'(u)=(-1)^\epsilon$, put $\psi_\p'=(\phi_\p)^\epsilon$.

Put $\Sigma(\q)=\Sigma\cup\{\q\}$. We have
$\O_{K,\Sigma}^\times \langle u\rangle=\O_{K,\Sigma(\q)}^\times$. Indeed,
the inclusion $\O_{K,\Sigma}^\times\langle u\rangle \subseteq
\O_{K,\Sigma(\q)}^\times$ follows from the choice of $u$. Conversely, if
$w\in\O_{K,\Sigma(\q)}^\times$, then
$w u^{-\ord_\q(w)}\in \O_{K,\Sigma}^\times$. To apply
Lemma~\ref{cftlemma} with $\Sigma(\q)$ in place of $\Sigma$, choose
$$
\psi\in\prod_{v\in\Sigma(\q)}\Hom(K_v^\times,\mu_2)\times
\prod_{v\notin\Sigma(\q)}\Hom(\O_v^\times,\mu_2)
$$
such that $\psi_v=1_v$ for $v\in\Sigma$, $\psi_\q=\psi_\q'$,
$\psi_\p=\psi_\p'$, and $\psi_v$ is trivial for
$v\notin\Sigma(\q)\cup\{\p\}$. By construction,
$\psi(u)=\psi_\q'(u)\psi_\p'(u)=(-1)^\epsilon(-1)^\epsilon=1$ and
$\psi(w)=1$ for every $w\in\O_{K,\Sigma}^\times$. It follows that
$\psi(w)=1$ for every $w\in\O_{K,\Sigma(\q)}^\times$.
Lemma~\ref{cftlemma} therefore gives a character
$\chi\in\Hom(G_K,\mu_2)$ such that $\chi_v=1_v$ for $v\in\Sigma$,
$\chi_\q=\psi_\q'$, $\chi_\p|_{\O_\p^\times}=\psi_\p'$, and $\chi_v$ is
unramified for $v\notin\Sigma(\q)\cup\{\p\}$.

The local conditions for $E$ and $E^\chi$ agree at every $v\neq\q$: for
$v\in\Sigma$ since $\chi_v$ is trivial, for $v=\p$ since
$H^1(K_\p,E[2])=0$, and for the remaining $v$ by
Proposition~\ref{localcond}. Hence
$$
\Sel_2(E^\chi/K)=\Sel_2(E/K,\psi'_\q)=\Sel_2(E/K)^\q,
$$
which contains $S$ and has dimension $r_2(E)+2$. This proves (i). By
Lemma~\ref{local}(ii), for $c\in\Sel_2(E^\chi/K)$ we have
$c_\q=\delta_\q^\chi(c(\eta))$. Thus $c(\eta)=0$ if and only if $c_\q=0$.
The classes satisfying this condition form the strict Selmer group at
$\q$, which is $S$. Evaluation at $\eta$ therefore induces an injection
$\Sel_2(E^\chi/K)/S\to E[2]$. Both spaces have dimension $2$, proving (ii). Finally, $\chi$ is ramified outside $\Sigma$ only at $\q$
and possibly at $\p$, and $(\tau,1,\q)$ and $(1,\sigma',\p)$ are
admissible triples. Lemma~\ref{localterm} gives
$$
\langle a,b\rangle_\chi-\langle a,b\rangle_E
=\langle a(\tau),b(\tau)\rangle_{\weil}
\qquad(a,b\in S),
$$
since the contribution of $\p$, if any, is
$\langle a(1),b(1)\rangle_{\weil}=0$. This proves (iii). Each character
$\chi$ is ramified at only finitely many primes, and the construction
gives a character ramified at $\q$ for each of infinitely many primes
$\q$. Hence we obtain infinitely many characters.
\end{proof}

\begin{proof}[Proof of Theorem~\ref{thm:main-elliptic} in the remaining case]
Suppose that $E(K)[2]=0$. Choose a complement $N$ to the kernel of $\langle\ ,\ \rangle_E$ in $S$.
Then $\dim_{\F_2}N=c_2(E)$ and the pairing restricts to a nondegenerate
pairing on $N$.

Apply Proposition~\ref{prop5} with $\tau=1$. This gives a quadratic
character $\psi_1 \in \Hom(G_K, \mu_2)$ ramified at a prime $\q\nmid2$. Since $(1,1,\q)$ is an admissible triple, $\q$ splits completely in $K(E[4])$ and $\loc_\q(S)=0$.
Moreover,
$$
S\subseteq\Sel_2(E^{\psi_1}/K),
\qquad
\dim_{\F_2}\Sel_2(E^{\psi_1}/K)=r_2(E)+2,
\qquad
\langle a,b\rangle_{\psi_1}=\langle a,b\rangle_E
\quad(a,b\in S).
$$
Choose $\eta\in I_\q$ such that $\psi_1(\eta)=-1$. By
Proposition~\ref{prop5}(ii), evaluation at $\eta$ induces an
isomorphism
$$
\Sel_2(E^{\psi_1}/K)/S \xrightarrow{\ \sim\ }E[2].
$$
Choose $P,Q\in E[2]$ such that $\langle P,Q\rangle_{\weil}=1$ in
$\Z/2\Z$. Then $P,Q$ form a basis of $E[2]$. Choose $u_0,v_0\in\Sel_2(E^{\psi_1}/K)$ with $u_0(\eta)=P$ and $v_0(\eta)=Q$.
The maps $x\mapsto\langle x,u_0\rangle_{\psi_1}$ and
$x\mapsto\langle x,v_0\rangle_{\psi_1}$ are linear forms on $N$.
Since $\langle\ ,\ \rangle_{\psi_1}$ agrees with $\langle\ ,\ \rangle_E$
on $N$ and is nondegenerate there, there exist $u_1,v_1\in N$ such that
$$
\langle x,u_1\rangle_{\psi_1}=\langle x,u_0\rangle_{\psi_1},
\qquad
\langle x,v_1\rangle_{\psi_1}=\langle x,v_0\rangle_{\psi_1}
\qquad(x\in N).
$$
Put $u=u_0+u_1$ and $v=v_0+v_1$. Then
$\langle N,u\rangle_{\psi_1}=\langle N,v\rangle_{\psi_1}=0$. Since
$\loc_\q(S)=0$, evaluation at $\eta$ vanishes on $N\subseteq S$, so
$u(\eta)=P$ and $v(\eta)=Q$. Put $S_1=\F_2u\oplus\F_2v$. The
isomorphism above gives
$\Sel_2(E^{\psi_1}/K)=S\oplus S_1$.

For the second twist, put
$$
\epsilon=1+\langle u,v\rangle_{\psi_1}\in\F_2,
\qquad
\tau=\eta^\epsilon\in G_L.
$$
Applying Proposition~\ref{prop5} to $E^{\psi_1}$, with auxiliary data for
$E^{\psi_1}$ and the image of $\tau$ in the corresponding Galois group,
gives a quadratic character $\psi_2$ ramified at a prime $\r\nmid 2$.
We may choose $\r\ne\q$ among the infinitely many admissible primes.
Its Frobenius acts as $\tau^2$, hence trivially on
$E^{\psi_1}[4]$, since $L(E^{\psi_1}[4])/L$ is a Boolean
extension by \cite[Lemma~1.8]{2snc}. 
Thus $\r$ splits completely in $K(E^{\psi_1}[4])$,
and Lemma~\ref{frobprime}(iii) gives
$\loc_\r(\Sel_2(E^{\psi_1}/K))=0$. Put $\chi_0=\psi_1\psi_2$. Then
$$
\Sel_2(E^{\chi_0}/K)=S\oplus S_1\oplus S_2,
\qquad \dim_{\F_2}S_2=2,
$$
and
$$
\langle a,b\rangle_{\chi_0}
=\langle a,b\rangle_{\psi_1}+\langle a(\tau),b(\tau)\rangle_{\weil}
\qquad(a,b\in S\oplus S_1).
$$
Since the restriction of every class to $G_L$ is a homomorphism, we
have $a(\tau)=\epsilon\, a(\eta)$. Since $a(\eta)=0$ for every $a\in S$, the pairings
$\langle\ ,\ \rangle_{\psi_1}$ and $\langle\ ,\ \rangle_{\chi_0}$
agree on $S\times S$, and
$\langle N,S_1\rangle_{\chi_0}
=\langle N,S_1\rangle_{\psi_1}=0$. 
For the basis $u,v$ of $S_1$, the choice of $\epsilon$ gives
$$
\begin{aligned}
\langle u,v\rangle_{\chi_0}
&=\langle u,v\rangle_{\psi_1}
  +\epsilon\langle u(\eta),v(\eta)\rangle_{\weil}\\
&=\langle u,v\rangle_{\psi_1}+\epsilon=1.
\end{aligned}
$$
Thus the alternating pairing $\langle\ ,\ \rangle_{\chi_0}$
is nondegenerate on $S_1$. Its restriction
to $N$ is nondegenerate as well, and $N$ is orthogonal to $S_1$, so the
pairing is nondegenerate on $N\oplus S_1$. We obtain
$$
r_2(E^{\chi_0})=r_2(E)+4,
\qquad
c_2(E^{\chi_0})\geq c_2(E)+2.
$$

For induction, choose $\eta'\in I_\r$ such that $\psi_2(\eta')=-1$.
By Proposition~\ref{prop5}(ii), evaluation at $\eta'$ vanishes on
$S\oplus S_1$ and identifies $S_2$ with $E[2]$. As above, we may add
elements of $N\oplus S_1$ to a basis of $S_2$ to make it orthogonal to
$N\oplus S_1$ without changing its evaluations at $\eta'$. Repeating
the second twist for $E^{\chi_0}$ with this basis and $N$ replaced by
$N\oplus S_1$ increases both the Selmer dimension and the dimension of
the chosen nondegenerate subspace by $2$. The construction supplies a
new prime with the same properties as $\r$, distinct from all preceding
twisting primes. After $n+1$ twists, we obtain
$$
r_2(E^\chi)=r_2(E)+2n+2
\quad \text{and} \quad
c_2(E^\chi)\geq c_2(E)+2n.
$$
At the last step, there are infinitely many choices, giving infinitely
many distinct characters $\chi$.
\end{proof}

This completes the proof of Theorem~\ref{thm:main-elliptic}.

Ouyang and Xie~\cite[Theorems~4.10 and~4.11]{OX22} proved that
the $n$-rank of $\Sha(A/F)$ is unbounded as $F$ ranges over
cyclic extensions of degree $n$ of a number field $K$, for any
abelian variety $A/K$ and any integer $n\geq2$.
When $n$ is a prime power, they further showed that this
unboundedness can be achieved while keeping the Mordell--Weil
ranks uniformly bounded.
For an elliptic curve $E/K$ and $n=2$, their bound is
$\rank\, E(F)\leq\rank\, E(K)+3r_2(E)+12$.
The following corollary sharpens this bound and establishes
simultaneous growth of the $2$-torsion in the Tate--Shafarevich
groups of $E$ over $F$ and of the corresponding quadratic
twists over $K$.

\begin{cor}\label{cor:quadraticext}
Let $E$ be an elliptic curve over a number field $K$.
For every integer $n\geq1$, there are infinitely many quadratic
extensions $F/K$ with corresponding quadratic characters $\chi$
such that
$$
\dim_{\F_2}\operatorname{im}\bigl(
\Sha(E^\chi/K)[2]\longrightarrow\Sha(E/F)[2]
\bigr)\geq 2n
$$
and
$$
\rank\, E(F)\leq \rank\, E(K)+r_2(E)-c_2(E)-\dim_{\F_2} E(K)[2]+2,
$$
where the map is induced by restriction and the isomorphism
$E^\chi\simeq E$ over $F$.
In particular, both
$\dim_{\F_2}\Sha(E^\chi/K)[2]$ and
$\dim_{\F_2}\Sha(E/F)[2]$ can be simultaneously arbitrarily
large while $\rank\, E(F)$ remains bounded independently of $n$.
\end{cor}

\begin{proof}
Fix $n\geq1$ and choose an integer $t\geq1$ such that
$$
2t+c_2(E)-\dim_{\F_2}(E(K)/2E(K))\geq 2n.
$$
By Theorem~\ref{thm:main-elliptic}, there are infinitely many
quadratic characters $\chi\in\Hom(G_K,\mu_2)$ such that
$$
r_2(E^\chi)=r_2(E)+2t+2,
\qquad
c_2(E^\chi)\geq c_2(E)+2t.
$$
Let $F/K$ be the quadratic extension corresponding to
such a character $\chi$.
Recall that there is an exact sequence
$$
0\too E^\chi\too\operatorname{Res}_{F/K}(E)
\xrightarrow{N_{F/K}}E\too0.
$$
Taking Galois cohomology and applying Shapiro's lemma,
we obtain an exact sequence
$$
0\too\frac{E(K)}{N_{F/K}E(F)}
\too H^1(K,E^\chi)\too H^1(F,E).
$$
By compatibility with localization, the last map induces
a homomorphism
$$
\varphi_\chi\colon
\Sha(E^\chi/K)[2]\too\Sha(E/F)[2]
$$
whose kernel is contained in $E(K)/N_{F/K}E(F)$.
Since $2E(K)\subseteq N_{F/K}E(F)$, we have
\begin{align*}
\dim_{\F_2}\operatorname{im}(\varphi_\chi)
&\geq \dim_{\F_2}\Sha(E^\chi/K)[2]
-\dim_{\F_2}(E(K)/2E(K))\\
&\geq c_2(E)+2t-\dim_{\F_2}(E(K)/2E(K))\\
&\geq 2n.
\end{align*}

Moreover, \eqref{eqrank} gives
\begin{align*}
\rank\, E(F)
&=\rank\, E(K)+\rank\, E^\chi(K)\\
&\leq \rank\, E(K)+r_2(E^\chi)-c_2(E^\chi)-\dim_{\F_2} E(K)[2]\\
&\leq \rank\, E(K)+r_2(E)-c_2(E)-\dim_{\F_2} E(K)[2]+2.
\end{align*}
Since distinct quadratic characters give distinct quadratic
extensions, the result follows.
\end{proof}

\subsection{Elliptic curves with full rational $2$-torsion}
Suppose that $E(K)[2]=E[2]$. Under the additional assumption
that $[K(E[4]):K]>4$, we show that the first twist
discussed in Remark~\ref{rem:firsttwist} can be omitted.
Consequently, for every $n\geq1$, we can increase both the
$2$-Selmer dimension and the rank of the induced Cassels--Tate
pairing by exactly $2n$ in $n$ successive twists
(see Proposition~\ref{ellipticcase}).

\begin{lem}\label{nonsingularmatrix}
Let $V$ be a subspace of $M_2(\F_2)$. Assume that
$\dim_{\F_2}V \ge 3.$ Then $V$ contains a nonsingular matrix.
\end{lem}
\begin{proof}
Let
$$
W=\mathrm{span}_{\F_2}\left\{
\begin{pmatrix}1&1\\0&1\end{pmatrix},
\begin{pmatrix}1&0\\1&1\end{pmatrix}
\right\}.
$$
Every nonzero element of $W$ is nonsingular. Since $\dim V\geq 3$ and
$\dim W=2$, we have
$$
\dim_{\F_2}(V\cap W) = \dim_{\F_2} V+\dim_{\F_2} W- \dim_{\F_2} (V+W)\geq 1.
$$
Thus $V\cap W$ contains a nonsingular matrix.
\end{proof}

\begin{lem}\label{galelement}
Let $E/K$ be an elliptic curve with $E(K)[2]=E[2]$ and
$[K(E[4]):K]>4.$ Then there exists $\tau\in G_K$ such that
$$
\langle \delta_2(P)(\tau),\delta_2(Q)(\tau)\rangle_\weil
=\langle P,Q\rangle_\weil
\qquad(P,Q\in E[2]).
$$
\end{lem}

\begin{proof}
Since $E(K)[2]=E[2]$, we have
$H^1(K,E[2])=\Hom(G_K,E[2])$.
Consider the homomorphism
$$
F:G_K\longrightarrow\operatorname{End}_{\F_2}(E[2])
\simeq M_2(\F_2),
\qquad F(\sigma)(P)=\delta_2(P)(\sigma).
$$
For $P\in E[2]$, choose $R\in E[4]$ such that $2R=P$.
Since $\delta_2(P)(\sigma)=\sigma R-R$, we have
$\ker(F)=G_{K(E[4])}$.
Thus
$$
\#\Im(F)=[K(E[4]):K]>4,
$$
so $\Im(F)$ is an $\F_2$-subspace of dimension at least $3$.
By Lemma~\ref{nonsingularmatrix}, we may choose $\tau\in G_K$
such that $F(\tau)$ is nonsingular.
Since $\det F(\tau)=1$, we have
$$
\begin{aligned}
\langle\delta_2(P)(\tau),\delta_2(Q)(\tau)\rangle_\weil
&=\langle F(\tau)(P),F(\tau)(Q)\rangle_\weil\\
&=\det F(\tau)\langle P,Q\rangle_\weil\\
&=\langle P,Q\rangle_\weil.
\end{aligned}
$$
\end{proof}

\begin{prop}\label{ellipticcase}
Let $E$ be an elliptic curve over a number field $K$ with $E(K)[2]=E[2]$ and
$[K(E[4]):K]>4.$ Then, for every integer $n\ge 1,$ there are infinitely
many $\chi\in\Hom(G_K,\mu_2)$ such that
$$
r_2(E^\chi)=r_2(E)+2n \quad \text{and} \quad c_2(E^\chi)=c_2(E)+2n.
$$
\end{prop}
\begin{proof}
Put
$$
S=\Sel_2(E/K),\qquad U=\delta_2(E[2]).
$$
By Lemma~\ref{galelement}, choose $\tau\in G_K$ such that
$\langle\delta_2(P)(\tau),\delta_2(Q)(\tau)\rangle_{\weil}
=\langle P,Q\rangle_{\weil}$ for $P,Q\in E[2]$. In particular,
evaluation at $\tau$ gives an isomorphism $U\to E[2]$. Thus, putting
$$
S_0=\{a\in S:a(\tau)=0\},
$$
we have $S=S_0\oplus U$. Since $U$ is the Kummer image of rational
points, it lies in the kernel of $\langle\ ,\ \rangle_E$. Hence the restriction of $\langle\ ,\ \rangle_E$ to $S_0\times S_0$
has rank $c_2(E)$.

Since $L=K$, we may apply Proposition~\ref{twist} with this $\tau$ and
$\omega=1$. By parts (i), (iv) and (v), there are infinitely many quadratic
characters $\chi=\chi_d$, each ramified at a prime $\q\nmid2$ that
splits completely in $K(E[4])$ and satisfies $\loc_\q(S)=0$, such that
$$
\Sel_2(E^d/K)=S_0\oplus U\oplus U_d,
\qquad
U_d=\delta_2^d(E^d[2]),
$$
where $\dim_{\F_2}U_d=2$, and
$$
\langle a,b\rangle_d
=\langle a,b\rangle_E+\langle a(\tau),b(\tau)\rangle_{\weil}
\qquad(a,b\in S).
$$
The restriction of $\langle\ ,\ \rangle_d$ to $S_0$ agrees with that of
$\langle\ ,\ \rangle_E$. Also, $S_0$ and $U$ are orthogonal under
$\langle\ ,\ \rangle_d$. For $P,Q\in E[2]$, we have
$$
\langle\delta_2(P),\delta_2(Q)\rangle_d
=\langle\delta_2(P)(\tau),\delta_2(Q)(\tau)\rangle_{\weil}
=\langle P,Q\rangle_{\weil}.
$$
Thus the restriction of $\langle\ ,\ \rangle_d$ to $U$ is nondegenerate.
Moreover, $U_d$ lies in the kernel of $\langle\ ,\ \rangle_d$, since it is the Kummer image of
rational points on $E^d$. We conclude that
$$
r_2(E^d)=r_2(E)+2,
\qquad
c_2(E^d)=c_2(E)+2.
$$
This proves the case $n=1$. For $n\geq2$, we continue as in the proof
of Theorem~\ref{thm:general-body} in the case of full rational
$2$-torsion.
Choose $\eta\in I_\q$ with $\chi_d(\eta)=-1$, and let
$(\Sigma_d,M_d)$ be auxiliary data for $E^d$.
Since $K(E^d[2])=K$, we may apply Proposition~\ref{twist}
to $E^d$ with $\tau=\eta|_{M_d}$ and $\omega=1$.
We may choose $\r\neq\q$ among the infinitely many admissible primes.

Let $\psi$ be the resulting quadratic character, and put
$\chi=\chi_d\psi$. By Proposition~\ref{twist}(iv) and (v), we have
$$
\Sel_2(E^\chi/K)=S\oplus U_d\oplus U_\chi,
\qquad U_\chi=\delta_2^\chi(E^\chi[2]),
$$
and
$$
\langle a,b\rangle_\chi
=\langle a,b\rangle_d
+\langle a(\eta),b(\eta)\rangle_{\weil}
\qquad(a,b\in S\oplus U_d).
$$
Since $a(\eta)=0$ for every $a\in S$, the pairings
$\langle\ ,\ \rangle_\chi$ and $\langle\ ,\ \rangle_d$
agree on $S\times S$, and
$\langle S,U_d\rangle_\chi=\langle S,U_d\rangle_d=0$.
Moreover, by Proposition~\ref{twist}(iii) and (iv), for $P,Q\in E[2]$,
$$
\langle\delta_2^d(P),\delta_2^d(Q)\rangle_\chi
=\langle\delta_2^d(P)(\eta),\delta_2^d(Q)(\eta)\rangle_{\weil}
=\langle P,Q\rangle_{\weil}.
$$
Thus $\langle\ ,\ \rangle_\chi$ is nondegenerate on $U_d$,
while $U_\chi$ lies in its kernel.
It follows that
$$
r_2(E^\chi)=r_2(E^d)+2,\qquad
c_2(E^\chi)=c_2(E^d)+2.
$$
By Proposition~\ref{twist}(i), we have $\loc_\r(S\oplus U_d)=0$.
Choose $\eta'\in I_\r$ such that $\chi(\eta')=-1$.
Repeating the argument with $S$, $U_d$, and $\eta$ replaced by
$S\oplus U_d$, $U_\chi$, and $\eta'$, respectively, proves
the assertion by induction.
At the last step, there are infinitely many choices of the
twisting prime, giving infinitely many distinct characters.
\end{proof}

\begin{rem}
The hypothesis $[K(E[4]):K]>4$ in
Proposition~\ref{ellipticcase} holds generically among elliptic
curves with full rational $2$-torsion.
Indeed, every such elliptic curve admits a model
$$
E:y^2=x(x-a)(x-b)
$$
for some $a,b\in K$ with $ab(a-b)\neq0$, and we have
$$
K(E[4])=K(i,\sqrt{a},\sqrt{b},\sqrt{a-b}).
$$
Let $s$ and $t$ be indeterminates over $K$.
Since $s$, $t$, and $s-t$ are linearly independent in $K(i)(s,t)^\times/(K(i)(s,t)^\times)^2$, we have
$$
[K(s,t)(i,\sqrt{s},\sqrt{t},\sqrt{s-t}):K(s,t)]
=8[K(i):K].
$$
Hence, by Hilbert's irreducibility theorem, outside a thin
subset of the parameter space $K^2$, we have
$$
[K(E[4]):K]=
\begin{cases}
16 & \text{if } i\notin K,\\
8  & \text{if } i\in K.
\end{cases}
$$
\end{rem}

Under an additional hypothesis, the next corollary determines the
Mordell--Weil rank and the $2$-primary part of the Tate--Shafarevich
group of the twists in Proposition~\ref{ellipticcase}.

\begin{cor}\label{rank0twist}
Let $E/K$ be an elliptic curve such that
$$
E(K)[2]=E[2],\qquad \rank \, E(K)=0,\qquad [K(E[4]):K]>4.
$$
Suppose that $\Sha(E/K)[2^\infty]\simeq(\Z/2\Z)^{2k}$. Then, for every
integer $n\geq1$, there are infinitely many $\chi\in\Hom(G_K,\mu_2)$
such that
$$
\rank \, E^\chi(K)=0,\qquad
\Sha(E^\chi/K)[2^\infty]\simeq(\Z/2\Z)^{2k+2n}.
$$
\end{cor}
\begin{proof}
The hypothesis gives $2\Sha(E/K)[4]=0$, hence $r_2(E)-c_2(E)=2$.
Proposition~\ref{ellipticcase} gives twists $\chi=\chi_d$ for which
$$
r_2(E^d)=r_2(E)+2n \quad \text{and} \quad c_2(E^d)=c_2(E)+2n,
$$
and hence $r_2(E^d)-c_2(E^d)=r_2(E)-c_2(E)=2.$ Since
$$
2=r_2(E^d)-c_2(E^d)
=\rank \, E^d(K)+2+\dim_{\F_2}2\Sha(E^d/K)[4],
$$
both $\rank \, E^d(K)$ and $2\Sha(E^d/K)[4]$ vanish. In particular, there
is no element of order $4$ in $\Sha(E^d/K)[4]$, so $\Sha(E^d/K)[2^\infty]=\Sha(E^d/K)[2]$.
The Kummer exact sequence now gives
$\dim_{\F_2}\Sha(E^d/K)[2]=r_2(E^d)-2=2k+2n$.
\end{proof}

\begin{rem}\label{rank0rem}
Let $E/\Q : y^2=x^3-9x=x(x-3)(x+3)$ be the elliptic curve with Cremona
label 288d1. Then $E(\Q)[2]=E[2]$ and
$$
\Q(E[4])=\Q(i,\sqrt{2},\sqrt{3}),
\qquad [\Q(E[4]):\Q]=8.
$$
A $2$-descent gives $r_2(E)=2$. Hence $\rank \, E(\Q)=0$ and
$\Sha(E/\Q)[2^\infty]=0$.

In the construction of Proposition~\ref{ellipticcase} with $n=1$, the
character $\chi$ is trivial at the infinite place and ramified only at
$\q=(q)$, so $\chi=\chi_q$ with $q\equiv1\pmod4$. Since $q$ splits
completely in $\Q(E[4])$, we have $q\equiv1\pmod{24}$. Thus there are
infinitely many primes $q\equiv1\pmod{24}$ such that
$$
\rank  \,E^{(q)}(\Q)=0,\qquad
\Sha(E^{(q)}/\Q)[2^\infty]\simeq(\Z/2\Z)^2.
$$
Since $E^{(q)}$ has the equation $y^2=x^3-(3q)^2x$, each such $3q$ is a
non-congruent number.
\end{rem}

\section*{Acknowledgments}
The authors are grateful to Yongxiong Li for the discussions that inspired
the main results of this paper.
The first author was supported by the National Research Foundation
of Korea (NRF) grant funded by the Korea government (MSIT)
(RS-2024-00342122). 
The second author was supported by the National Research Foundation
of Korea (NRF) grant funded by the Korea government (MSIT)
(RS-2025-23525445).

\end{document}